\documentclass[default]{sn-jnl}% Default

\usepackage{anyfontsize}
\usepackage{amssymb}
\usepackage{amsthm}
\usepackage{cmap}
\usepackage{hyperxmp}
\usepackage{mathtools}
\usepackage{tikz-cd}
\usepackage{program}
\mathtoolsset{showonlyrefs}
\usepackage{enumerate}
\usepackage{todonotes}
\usepackage{enumitem}
\usepackage{lineno}
\theoremstyle{thmstyleone}%
\newtheorem{thm}{Theorem}[section]% meant for sectionwise numbers
\newtheorem{cor}[thm]{Corollary}
\newtheorem{prop}[thm]{Proposition}% 
\newtheorem{lem}[thm]{Lemma}

\theoremstyle{thmstyletwo}%
\newtheorem{example}{Example}%
\newtheorem{rem}{Remark}%
\newtheorem*{example*}{Example}

\theoremstyle{thmstylethree}%

\newcommand{\ZZ}{\mathbb{Z}} % integer numbers
\newcommand{\RR}{\mathbb{R}} % real numbers
\newcommand{\Diff}{\mathrm{Diff}}       % group of smooth diffeomorphism
\newcommand{\Met}{\mathrm{Met}}			% space of metrics
\newcommand{\Imm}{\mathrm{Imm}}         % space of smooth immersions
\newcommand{\Rn}{\mathbb{R}^{n}}                    % real space of dimension d
\newcommand{\norm}[1]{\left\Vert#1\right\Vert}  
\newcommand{\normw}[1]{\left\Vert#1\right\Vert^{\on{w}}}% norm
\newcommand{\abs}[1]{\left\vert#1\right\vert}           % modulus
\DeclareMathOperator{\tr}{tr} %

\let\on=\operatorname
\def\SO{\on{SO}}

\def\distnm{\on{dist}^{\Omega^1_+}_x}
\def\distnm{\on{dist}_{n\times m}}

\def\distnmw{\on{d}^{w}_{n\times m}}
\def\rank{\on{rank}}

\def\Om{\Omega^1_+(M,\RR^n)}
\def\wOm{\Omega^{1,w}_+(M,\RR^n)}

\begin{document}

% Mathematische Zeitschrift

\title[]{The metric geometry of weighted vector-valued one-forms}

%%=============================================================%%

\author*[1]{\fnm{Zhe} \sur{Su}}\email{zhs0011@auburn.edu}

\affil[1]{\orgdiv{Department of Mathematics and Statistics}, \orgname{Auburn University}, \orgaddress{\street{305 W. Samford Avenue}, \city{Auburn}, \postcode{36849}, \state{AL}, \country{USA}}}


\abstract{In this article we introduce a diffeomorphism-invariant Riemannian metric on the infinite dimensional space of weighted full-ranked $\RR^n$-valued one-forms on a smooth, orientable and compact manifold of dimension $m\leq n$. The metric extends the generalized Ebin metric by incorporating a weighted measure on the underlying manifold. We derive the geodesic equation and obtain explicit solutions to the geodesic initial value problem. It follows that the space is geodesically and metrically incomplete. We prove that the squared induced geodesic distance equals the integral of the squared fiber distances for arbitrary endpoints when $n\geq 2m+1$ and within each path component when $n\geq m+2$. For $n=m+1$, we provide one explicit counterexample showing that this distance equality can fail even for endpoints connected by a smooth path. Using the distance equality, we characterize the metric completion of the space of weighted full-ranked one-forms when $n\geq m+2$.}

% \keywords{Space of vector-valued one-forms, the generalized Ebin metric, metric completion}

% \pacs[MSC Classification]{58D15}

\maketitle

\section{Introduction}

We introduce a diffeomorphism-invariant $L^2$-metric, called the weighted generalized Ebin metric, on the infinite dimensional space of weighted full-ranked one-forms defined by $\wOm := \Om\times C^{\infty}(M)$. The metric extends the generalized Ebin metric introduced by Bauer et al. \cite{bauer2021oneforms} defined on the space of full-ranked one-form $\Om$ by incorporating a weighted measure $e^{-\rho}d\mu_g$ on $M$, where $(\alpha,\rho)\in\wOm$ and $g=\alpha^T\alpha$ is the metric induced by $\alpha$. In this paper, we study the resulting metric geometry of the weighted generalized Ebin metric, including the geodesics, geodesic distance and metric completion.

Our main contributions are twofold. First, we derive explicit solutions to the geodesic initial value problem for arbitrary initial conditions. The weighted generalized Ebin metric \eqref{eq:metric.OneForms.weighted} on the space $\wOm$ is define as the integral over $M$ of a Riemannian metric defined on the fiber, i.e., the space of weighted full rank tensors $(\RR^n\otimes T^*_xM)_+\times\RR$, which can be identified with the space of weighted full rank $n\times m$ matrices $M_+(n,m)\times\RR$. The pointwise nature of our metric reduces the study of the geodesic equation to the finite-dimensional space $M_+(n,m)\times\RR$. The corresponding system can be solved explicitly, as presented in Theorem \ref{thm:ODEsolution}. Applying these formula pointwise leads to the geodesics on the space of weighted full-ranked one-forms $\wOm$. A consequence is the geodesic and metric incompleteness of the space $\wOm$.

Our second main result concerns the induced geodesic distance of the weighted generalized Ebin metric. We restrict ourselves to the case $n>m$ to keep the presentation simple, as for $n=m$ each fiber has two connected components and one therefore needs to study the completion of each component separately. Denote by $d^w$ the induced geodesic distance on $\wOm$ and by $d^w_x$ the induced geodesic distance of the corresponding Riemannian metric on the fiber $(\RR^n\otimes T^*_xM)_+\times\RR$, depending on a fixed Riemmanian metric $g_0$ on $M$. Let $d\mu_{g_0}$ be the volume form induced by $g_0$. We prove that the geodesic distance $d^w$ is non-degenerate. Moreover, we have the following.
\begin{thm}\label{thm:distanceequality.introduction}
    If $n\geq m+2$, then the distance equality
\begin{align}\label{eq:distanceequality.introduction}
    d^w\!\left((\alpha_1, \rho_1), (\alpha_2, \rho_2)\right)^2 = \int_M d^w_x\left((\alpha_1, \rho_1)(x), (\alpha_2, \rho_2)(x)\right)^2 d\mu_{g_0},
\end{align}
holds for any $(\alpha_1, \rho_1), (\alpha_2, \rho_2)\in\wOm$ in the same path component. If $n\geq 2m+1$, then the space $\wOm$ is path connected, and the distance equality holds for arbitrary endpoints. The distance equality, however, fails when $n=m+1$ even for endpoints lying in the same path component.
\end{thm} 
Theorem \ref{thm:distanceequality.introduction} combines Theorem \ref{thm:distancequality} and Theorem \ref{thm:distancequality.weak}, whose proofs are given in Section \ref{sec:metricgeometry.weightedOneforms}, together with the counterexample \ref{ex.couterexample}. 
For the Ebin metric on the space of all Riemannian metrics, an analogue of the distance equality has been shown by Clarke \cite{clarke2013geodesics} and by Cavallucci \cite{cavallucci2022} for arbitrary endpoints in every dimension. A similar distance equality has also been stated by Cavallucci and Su \cite{cavallucci2023metric} for the generalized Ebin metric on the space of full-ranked one-forms. However, we show here that the distance equality requires additional assumptions on the dimension and the topology of fibers and thus does not extend to all $n>m$. The reason comes from the obstruction arising from the topology of the fibers. The pointwise nearly minimizing paths in the fibers may belong to different homotopy classes and thus may not realized by a global path that varies smoothly with $x\in M$. In Example \ref{ex.couterexample}, we provide one counterexample in our case when $n=m+1$, showing that the distance equality \eqref{eq:distanceequality.introduction} fails even when the endpoints can be connected by a smooth path in $\wOm$. The same obstruction occurs in the case of the generalized Ebin metric.

In all cases where the distance equality holds, we obtain the metric completion of the space of weighted full-ranked one-forms as a direct consequence of the distance equality \eqref{eq:distanceequality.introduction}. Characterizing the metric completion in the remaining case $n=m+1$ may involve considering the universal covers of the fibers, and we leave this for future work.

The paper is organized as follows. In Sect. \ref{sec:weightedGeneralizedEbinMetric}, we recall the generalized Ebin metric and then introduce the weighted generalized Ebin metric on the space of weighted full-ranked one-forms. We describe its invariance properties and also its connection to a weighted Ebin metric. In Sect. \ref{sec:metricgeometry.matrices}, we focus on the corresponding finite dimensional space of weighted full rank matrices, and study the geodesic equation and derive an explicit solution to the corresponding geodesic initial value problem. We then characterize the metric completion of the space of  weighted full rank matrices. In Sect. \ref{sec:metricgeometry.weightedOneforms}, we turn to the metric geometry of the space of weighted full-ranked one-forms. We present the geodesic formulas, establish the distance equality and provide a counterexample where it fails. Using the distance equality, we characterize the metric completion of the space of weighted full-ranked one-forms.

\section*{Background and motivation}
In the following, we discuss our motivation for the weighted generalized Ebin metric \eqref{eq:metric.OneForms.weighted} from three different angles.\\

\noindent\emph{Connection to the generalized Ebin metric.}
One motivation for introducing the weighted generalized Ebin metric comes directly from the generalized Ebin metric, which was introduced by Bauer et al. \cite{bauer2021oneforms} on the space of full-ranked $\RR^n$-valued one-forms $\Om$. The metric leads to interesting geometry, including its non-degeneracy, explicit formulas for geodesics and curvature, and the geodesic and metric incompleteness of the space. Its basic differential geometry was studied in detail in \cite{bauer2021oneforms}, and subsequently the metric completion of the space was characterized by Cavallucci and Su in \cite{cavallucci2023metric}. 

In many settings, the underlying manifold may be equipped with an additional weight, or equivalently a weighted measure. Our metric naturally extends the generalized Ebin metric by incorporating a weighted measure on the underlying manifold and thus allowing this weight to vary together with the one-form. This leads naturally to the question of how the additional weight affects the geometric structure of the space. In particular, we ask whether similar geometric results, such as explicit formulas for geodesics and characterizations of the induced geodesic distance and the metric completion, can be obtained in the weighted setting. \\

\noindent\emph{Connection to a weighted Ebin metric.}
It was shown in \cite{bauer2021oneforms} that the generalized Ebin metric connects closely to the Ebin metric on the space of all Riemannian metrics, which was introduced by Ebin \cite{ebin1970manifold}, see also DeWitt \cite{DeWitt67}. The Ebin metric has a wide range of applications in general relativity, Teichm{\"o}ller theory, mathematical statistics, and its geometry has been studied in detail \cite{gil1991riemannian, freed1989basic, clarke2010metric, clarke2011riemannian, clarke2013completion, clarke2013geodesics, cavallucci2022}. More precisely, the space $\Om$ equipped with the generalized Ebin metric and the space of all Riemannian metrics $\Met(M)$ with a scalar multiple of the Ebin metric is linked via the Riemannian submersion
\begin{align}
    \Om\to\Met(M), \quad \alpha\mapsto\alpha^T\alpha,
\end{align}
see \cite{bauer2021oneforms} and \cite{cavallucci2023metric} for more details. In our weighted setting, the corresponding projection is given by
\begin{align}
    \wOm\to\Met(M)\times C^{\infty}(M), \quad (\alpha, \rho)\mapsto(\alpha^T\alpha, \rho),
\end{align}
which is a Riemannian submersion when the space $\wOm$ equipped with the weighted generalized Ebin metric and the space $\Met(M)\times C^{\infty}(M)$ equiped with a weighted version of the Ebin metric, see Theorem \ref{thm:RiemannianSubmersion}. This connection gives another motivation for our study.\\

\noindent\emph{Connection to weighted shape analysis.}
In the field of mathematical shape analysis, one study shapes, in particular, the shapes of curves and surfaces, in which we often identify two parametrized objects that differ by a reparameterization. One common approach is to consider a Riemannian metric on the space of all parametrized objects that is invariant under the group of reparametrizations. Such a metric then induces a Riemannian metric on the quotient space of unparametrized objects, allowing the geometry of the resulting shape space to be analyzed.

By considering its pullback under the differential $d:\Imm(M,\RR^n)/\on{trans}\to\Om$ with $f\mapsto df$, the generalized Ebin metric, due to its diffeomorphism invariance, has been proven successful for shape analysis of curves and surfaces \cite{bauer2021oneforms,su2020shape,hartman2023elastic}. It gives rise to a family of metrics on the space of parametrized shapes \cite{su2020shape} that generalizes the general elastic metrics \cite{bauer2021oneforms,jermyn2012SRNF}, an important family of metrics in geometric shape analysis that measures deformations of shapes by penalizing different types of geometric changes.

In many applications, a shape, however, may also carry additional spatially varying weights or densities on the underlying manifold. Rather than treating the geometry of shape and the associated weight separately, it is more appropriate to consider them within a unified framework. Given an immersion $f\in\Imm(M,\RR^n)$ and a scalar function $\rho\in C^{\infty}(M)$, the pair $(df, \rho)$ is a weighted full-ranked one-form. This in fact gives an injection
\begin{align}
(\Imm(M, \RR^n)/\on{trans})\times C^{\infty}(M) \to\wOm, \quad (f, \rho)\mapsto (df, \rho). 
\end{align}
It is easy to verify that the pullback of our weighted generalized Ebin metric defines a Riemannian metric on the weighted immersions modulo translations, which is reparametrization invariant following directly from the diffeomorphism-invariance of our metric, see Sect. \ref{sec:groupactionAndInvariance}.
This property makes the weighted generalized Ebin metric a natural candidate for the weighted shape analysis.

\section{The weighted generalized Ebin metric}
\label{sec:weightedGeneralizedEbinMetric}

Let $M$ be a smooth, compact, orientable manifold (possibly with boundary) of dimension $m$ and let $n>m$. We denote by $\Omega^1(M,\mathbb R^n)$ the space of smooth $\mathbb R^n$-valued one-forms on $M$, i.e., the Fr{\'e}chet vector space of smooth sections of the tensor product bundle $\mathbb R^n\otimes T^*M$. 
% For each $x\in M$, a one-form $\alpha\in\Omega^1(M,\RR^n)$ can be naturally viewed as a linear map $\alpha(x): T_xM\to\RR^n$ that varies smoothly with $x\in M$. If $\alpha(x)$ is injective for all $x\in M$, then it is called full-ranked one-form. Denote by $\Omega^1_+(M,\mathbb R^n)$ the space of full-ranked one-forms. Then it is an smooth Fr{\'e}chet manifold with tangent space the space of all one-forms $\Omega^1(M,\RR^n)$. 
In local coordinates $\{x^j, j\!=\!1,\ldots, m\}$, with respect to the standard basis $\{e_i, i\!=\!1,\ldots,n\}$ of $\RR^n$ and the basis $\{dx^j, j\!=\!1,\ldots, m\}$ of $T_x^*M$, each one-form $\alpha\in\Omega^1(M,\RR^n)$ can be represented as a $n\times m$ matrix, namely $\alpha(x) = \alpha^i_j e_i\otimes dx^j$. If $\alpha(x)$ has rank $m$ for all $x\in M$, then $\alpha$ is called a full-ranked one-form. Denote by $\Omega^1_+(M,\mathbb R^n)$ the space of full-ranked $\mathbb R^n$-valued one forms and by $(\RR^n\otimes T^*M)_+$ the fiber bundle with each fiber $(\RR^n\otimes T^*_xM)_+$ at $x\in M$ the space of full-ranked elements in $\RR^n\otimes T^*_xM$. The space $\Omega^1_+(M,\mathbb R^n)$ is a smooth Fr{\'e}chet manifold with tangent space the space of all one-forms $\Omega^1(M,\RR^n)$.

Let $\alpha\in\Om$. The $(2,1)$ contraction $\alpha^T\alpha := C(\alpha^T\!\otimes\!\alpha)$ of the tensor product $\alpha^T\otimes\alpha$ with respect to the Euclidean inner product on $\Rn$ defines a Riemannian metric on $M$, which then induces a dual dual metric $(\alpha^T\alpha)^{-1}$ on the cotangent bundle $T^*M$. The generalized Ebin metric \cite{bauer2021oneforms} is given by
\begin{align}\label{eq:metric.OneForms}
G_{\alpha}(\zeta, \eta) &= \int_M\tr\left(\zeta(\alpha^T\alpha)^{-1}\eta^T\right)d\mu_{g},
\end{align}
where $d\mu_g$ is the volume form induced by the metric $g = \alpha^T\alpha$. Here we suppress the dependence on $x$ in the integrand for simplicity. The product $\zeta(\alpha^T\alpha)^{-1}\eta^T$ can be interpreted as a tensor contraction or as a matrix multiplication in local coordinates. The generalized Ebin metric \eqref{eq:metric.OneForms} does not depend on the choice of the background metric on $M$ following directly from its definition.

Let $g_0$ be a fixed metric on $M$ with the induced volume form $d\mu_{g_0}$. The generalized Ebin metric \eqref{eq:metric.OneForms} can also be formulated as 
\begin{align}\label{eq:metric.OneForms.g0}
G_{\alpha}(\zeta, \eta) &= \int_M\tr\left(\zeta(\alpha^T\alpha)^{-1}\eta^T\right)\sqrt{\det\left(g_0^{-1}\alpha^T\alpha\right)}d\mu_{g_0},
\end{align}
where the integrand defines a metric on the fiber $(\RR^n\otimes T^*_xM)_+$. By choosing an orthonormal basis of $T_xM$ with respect to $g_0$ and the standard basis of $\RR^n$, the fiber can be identified with the space of full rank $n\times m$ matrices $M_+(n,m)$. Let $a\in M_+(n,m)$ and $u, v\in T_aM_+(n,m)\cong M(n,m)$. The corresponding Riemannian metric on the space of full rank matrices $M_+(n,m)$ is 
\begin{align}\label{eq:metric.matrices}
\langle u, v\rangle_{a} = \tr\left(u(a^Ta)^{-1}v^T\right)\sqrt{\det(a^Ta)}.
\end{align}
The pointwise nature of the generalized Ebin metric \eqref{eq:metric.OneForms} enables one to reduce the analysis of many aspects of its geometry to the study of the metric \eqref{eq:metric.matrices} on the finite dimensional space of matrices $M_+(n,m)$. We refer to \cite{bauer2021oneforms} for the basic differential geometry of the generalized Ebin metric, including its invariance properties, explicit formulas for geodesics and curvature, and its connection to the Ebin metric, and to \cite{cavallucci2023metric} for its metric completion. Its applications to the study of shapes of curves and surfaces can be found in \cite{bauer2021oneforms,su2020shape,hartman2023elastic}.

\subsection{The weighted generalized Ebin metric}

To extend the generalized Ebin metric \eqref{eq:metric.OneForms} to the weighted setting, we consider the space of weighted full-ranked one-forms $\wOm:=\Omega^1_+(M,\RR^n)\times C^{\infty}(M)$, which consists of all full-ranked smooth sections of the tensor product bundle $(\RR^n\otimes T^*M)_+\times\RR$ and is also a smooth Fr{\'e}chet manifold. We call each element $(\alpha,\rho)\in\wOm$ a weighted full-ranked $\RR^n$-valued one-form. The tangent space at $(\alpha,\rho)$ can be identified with the space of weighted one-forms $T_{(\alpha,\rho)}\wOm\cong\Omega^{1,w}(M,\mathbb R^n):=\Omega^1(M,\mathbb R^n)\times C^\infty(M)$. Each pair $(\alpha,\rho)$ determines a weighted measure $e^{-\rho}d\mu_g$ on $M$ with $g=\alpha^T\alpha$ being a metric on $M$. Given $(\zeta, \sigma), (\eta, \tau)\in T_{(\alpha, \rho)}\wOm$, we define the weighted generalized Ebin metric as follows:
% \todo{leave $hk$ for Ebin metric}
\begin{align}\label{eq:metric.OneForms.weighted}
G^w_{(\alpha, \rho)}\left((\zeta, \sigma), (\eta, \tau)\right) = \int_M\left(\tr\left(\zeta(\alpha^T\alpha)^{-1}\eta^T\right) + \lambda \sigma\tau\right)e^{-\rho}d\mu_{g},
\end{align}
where $\lambda>0$. It is clear to see from the formula \eqref{eq:metric.OneForms.weighted} that the metric $G^w$ is also independent of the original metric on $M$. The first term is basically a modification of the generalized Ebin metric \eqref{eq:metric.OneForms} with respect to the weighted measure $e^{-\rho}d\mu_g$, and the second term defines a weighted Riemannian metric on the space of smooth functions $C^{\infty}(M)$.

As in the case of the generalized Ebin metric \eqref{eq:metric.OneForms.g0}, we have another formulation of the metric \eqref{eq:metric.OneForms.weighted} in terms of the fixed metric $g_0$:
\begin{align}\label{eq:metric.OneForms.weighted.g0}
G^w_{(\alpha, \rho)}\left((\zeta, \sigma), (\eta, \tau)\right)\!=\! \int_M\!\left(\tr\left(\zeta(\alpha^T\alpha)^{-1}\eta^T\right)\!+\!\lambda \sigma\tau\right)e^{-\rho}\sqrt{\det\left(g_0^{-1}\alpha^T\alpha\right)}d\mu_{g_0}.
\end{align}
For each $x\in M$, the integrand defines a Riemannian metric on the fiber $(\RR^n\otimes T^*_xM)_+\times\RR$, which we refer to as the weighted fiber metric. Using an orthonormal basis of $T_xM$ with respect to $g_0$ and the standard basis of $\RR^n$, the fiber $(\RR^n\otimes T^*_xM)_+\times\RR$ is isometric to the space of weighted full rank matrices $M_+(n,m)\times\RR$ equipped with the Riemannian metric 
\begin{align}\label{eq:metric.weightedmatrices}
\left\langle((u, y), (v, z)\right\rangle^w_{(a, r)} = \left(\tr\left(u(a^Ta)^{-1}v^T\right) + \lambda yz\right)e^{-r}\sqrt{\det(a^Ta)}.
\end{align}
Similar to the generalized Ebin metric \eqref{eq:metric.OneForms}, the geometry of the weighted generalized Ebin metric \eqref{eq:metric.OneForms.weighted} can be studied pointwise through the corresponding metric \eqref{eq:metric.weightedmatrices} on the finite dimensional space of weighted matrices $M_+(n,m)\times\RR$.

\begin{rem}
For a fixed full-ranked one-form $\alpha$, the second term $\int_M\sigma\tau e^{-\rho}d\mu_{\alpha}$ in our metric \eqref{eq:metric.OneForms.weighted} connects closely to the Fisher-Rao metric \cite{friedrich1991fisher,khesin2013geometry} defined on the space of volume forms $\on{Vol}(M)$. In fact, we consider the map $\Phi:C^{\infty}(M)\to\on{Vol}(M)$ with $\Phi(\rho) = e^{-\rho}d\mu_g$, where $g=\alpha^T\alpha$. Differentiating it we obtain
\begin{align}
    d\Phi(\rho)(\sigma) = -\sigma e^{-\rho}d\mu_g = -\sigma\Phi(\rho).
\end{align}
It follows immediately that
\begin{align}
\int_M\sigma\tau e^{-\rho}d\mu_{\alpha} = \int_M\frac{d\Phi(\rho)(\sigma)}{\Phi(\rho)}\frac{d\Phi(\rho)(\tau)}{\Phi(\rho)}\Phi(\rho),
\end{align}
which is exactly the pullback of the Fisher-Rao metric under $\Phi$.
\end{rem}

% \todoinline{Define the distance and also maybe the weighted volume element}

\subsection{Group actions and invariance properties}
\label{sec:groupactionAndInvariance}
% \begin{itemize}
%     \item pointwise left multiplication with $\on{O}(n)$
%     \item right action of the diffeomorphism group
% \end{itemize}

Next, we describe two important invariances of our metric \eqref{eq:metric.OneForms.weighted} under actions of two groups on the space of weighted full-ranked one-forms. We first consider the group $C^\infty(M,O(n))$ of smooth mappings from $M$ to the orthogonal group $\on{O}(n)$ with its left action on $\wOm$ defined as follows
\begin{align}\label{eq:leftaction.O}
    C^{\infty}(M, \on{O}(n))\times\wOm&\to\wOm\\
    (O, (\alpha, \rho))&\mapsto (O\alpha, \rho),
\end{align}
where $(O\alpha)(x) = O(x)\alpha(x)$ for $x\in M$ is the pointwise left multiplication. The other one is the diffeomorphism group
\begin{align}
 \Diff(M) = \{\gamma\in C^{\infty}(M, M)\,\vert\,\gamma \text{ is bijective and } \gamma^{-1}\in C^{\infty}(M, M)\},
\end{align}
which acts on $\wOm$ by
\begin{align}\label{eq:rightaction.Diff}
    \wOm\times\Diff(M)&\to\wOm\\
    ((\alpha,\rho), \gamma)&\mapsto(\gamma^*\alpha, \rho\circ\gamma),
\end{align}
where $(\gamma^*\alpha)(x) = \alpha(\gamma(x))\circ d\gamma(x)$ is the pullback.

We have the following results.
\begin{lem}\label{lem:metric.invar}
Let $(\alpha,\rho)\in\wOm$ and $(\zeta, \sigma), (\eta, \tau)\in T_{(\alpha, \rho)}\wOm$.
\begin{enumerate}[wide, labelwidth=!, labelindent=0pt]
\item The metric \eqref{eq:metric.OneForms.weighted} is invariant under the left action \eqref{eq:leftaction.O} of the group $C^{\infty}(M,\on{SO}(n))$, i.e., for any smooth function $O:M\to\on{O}(n)$, we have
\begin{align}
G^w_{(\alpha,\rho)}((\zeta, \sigma), (\eta, \tau)) = G^w_{(O\alpha, \rho)}((O\zeta, \sigma), (O\eta, \tau))
\end{align}
\item The metric \eqref{eq:metric.OneForms.weighted} is invariant under the right action \eqref{eq:rightaction.Diff} of the diffeomorphism group $\Diff(M)$, i.e., for any $\gamma\in\Diff(M)$, we have
\begin{align}
G^w_{(\alpha,\rho)}((\zeta, \sigma), (\eta, \tau)) = G^w_{(\gamma^*\alpha, \rho\circ\gamma)}((\gamma^*\zeta, \sigma\circ\gamma), (\gamma^*\eta, \tau\circ\gamma))
\end{align}
\end{enumerate}
\end{lem}
\begin{proof}
    Using $(O\alpha)^TO\alpha = \alpha^T\alpha$ and the cyclic permutation property of the trace, the first invariance property can be obtained directly from the metric formula \eqref{eq:metric.OneForms.weighted}. 
    Note that $\sqrt{\det((\gamma^*\alpha)^T\gamma^*\alpha)} = \sqrt{\det((\alpha\circ\gamma)^T\alpha\circ\gamma)}\abs{\det(d\gamma)}$. The second invariance follows from the definition of the pullbacks of $\gamma, \zeta$ and $\eta$ under $\gamma$ and the change of variables.
\end{proof}

These two invariance properties are important as they allow us to study the quotient geometries under the corresponding group actions. For the generalized Ebin metric, the quotient geometries have been studied in \cite{bauer2021oneforms, cavallucci2023metric}, in which modding out by the action of $C^{\infty}(M,O(n))$ leads to the Ebin metric on the space of Riemannian metrics, and modding out by the diffeomorphism group $\Diff(M)$ identifies objects that differ by  reparametrizations. In our weighted setting, the corresponding quotients naturally lead to a weighted version of the Ebin metric on Riemannian metrics and to the geometry of the shape space of weighted objects that differ by reparametrizations. We leave the detailed study of these quotient geometries to future work.

\subsection{Connection to a weighted Ebin metric}
In this section, we introduce the weighted version of the Ebin metric \cite{ebin1970manifold, DeWitt67} and describe its connection to the weighted generalized Ebin metric \eqref{eq:metric.OneForms.weighted} via a Riemannian submersion. For the purpose of the paper, we only briefly discuss this connection and leave the detailed study of the geometry of the weighted Ebin metric to future work.

The space of all Riemannian metrics $\Met(M)$ consists of all smooth positive definte symmetric $(0,2)$ tensor fields on $M$. Its tangent space at $g\in\Met(M)$ is naturally identified with the space of all smooth symmetric $(0,2)$ tensor fields on $M$, denoted by $\Gamma(S^2T^*M)$. In our weighted setting, we define the space of weighted Riemannian metrics as $\Met^w(M):=\Met(M)\times C^{\infty}(M)$. Its tangent space at $(g, \rho)\in \Met^w(M)$ is then $(\Gamma(S^2T^*M)\times C^{\infty}(M)$, which we call the space of weighted symmetric $(0,2)$ tensor fields. For tangent vectors $(h, \sigma), (k, \tau)\in T_{(g,\rho)}\Met^w(M)$, we define the following metric
\begin{align}\label{eq:ebinMetric.weighted}
((h, \sigma), (k, \tau))^w_{(g,\rho)} = \int_M(\frac14\tr(g^{-1}hg^{-1}k)+\lambda\sigma\tau)e^{-\rho}d\mu_g,
\end{align}
where $\lambda>0$ and $d\mu_g$ is the volume form induced by $g$. 

We now consider the mapping
\begin{align}
    \tilde\pi:\wOm&\to\Met^w(M)\\
    (\alpha, \rho)&\mapsto(\alpha^T\alpha, \rho),
\end{align}
and we have the following result.

\begin{thm}\label{thm:RiemannianSubmersion}
Let $\wOm\neq\emptyset$. Then the mapping $\tilde\pi:\wOm\to\Met^w(M)$ is a Riemannian submersion, where the space $\wOm$ is equipped with the weighted generalized Ebin metric \eqref{eq:metric.OneForms.weighted} and the space $\Met^w(M)$ carries the weighted Ebin metric \eqref{eq:ebinMetric.weighted}.
\end{thm}
\begin{proof}
Note that the mapping $\tilde\pi$ is the product of the projection $\alpha\mapsto\alpha^T\alpha$ with the identity on $C^{\infty}(M)$. The result follows directly from \cite[Theorem 4.2]{bauer2021oneforms} for the generalized Ebin metric.
\end{proof}

% \todo{add details}

% \begin{remark}
% These two invariance properties are closedly related to the  shape-preserving transformation..
% \end{remark}

% \begin{enumerate}
%     \item First term, a generalized Ebin metric associated with the weighted manifold $(M, \alpha^T\alpha, e^{-\rho}\mu_{\alpha})$
%     \item then add the second term of the metric
% \end{enumerate}

\section{The metric geometry of the space of weighted full rank matrices}
\label{sec:metricgeometry.matrices}

The weighted generalized Ebin metric $\eqref{eq:metric.OneForms.weighted}$ on the space of weighted full-ranked one-forms $\Omega^{1,w}_+(M,\RR^n)$ is defined pointwise. Therefore, many aspects of its geometry can be reduced to the study of the finite dimensional space of weighted full rank matrices $M_+(n,m)\times\RR$. In this section, we focus on the space $M_+(n,m)\times\RR$ equipped with the metric \eqref{eq:metric.weightedmatrices}. We derive the geodesic equation and its explicit solution and characterize the metric completion of $M_+(n,m)\times\RR$.

\subsection{the geodesic equation}
We first present the geodesic equation of the Riemannian metric~\eqref{eq:metric.weightedmatrices}.

\begin{thm}\label{thm:geodesicequation}
The geodesic equation on $M_+(n, m)\times\RR$ with respect to the metric \eqref{eq:metric.weightedmatrices} is given by
\begin{align}\label{eq:geodesic.equations}
\begin{cases}
a_{tt} = a_t(a^Ta)^{-1}a_t^Ta + a_t(a^Ta)^{-1}a^Ta_t  - \tr\left(a(a^Ta)^{-1}a_t^T\right)a_t\\[0.3em]
\hspace{1in} - a(a^Ta)^{-1}a_t^Ta_t + \frac12\tr\left(a_t(a^Ta)^{-1}a_t^T\right)a + r_ta_t + \frac12\lambda r_t^2a\\[0.8em]
r_{tt} = \frac12 r_t^2 - \tr\left(a(a^Ta)^{-1}a_t^T\right)r_t  -\frac{1}{2\lambda}\tr\left(a_t(a^Ta)^{-1}a_t^T\right)
\end{cases}
\end{align}
\end{thm}
\begin{proof}
Let $(a(t), r(t)), 0\leq t\leq 1$ be a smooth curve in $M_+(n,m)\times\RR$ and $(\delta a, \delta r)$ be a smooth variation of the curve that vanishes at the endpoints. The energy functional of the curve is then given by
\begin{align}
E(a,r) = \frac12\int_0^1\left(\tr\left(a_t(a^Ta)^{-1}a_t^T\right)+\lambda r_t^2\right)e^{-r}\sqrt{\det(a^Ta)}dt.
\end{align}
To derive the geodesic equation, we first let $\delta r = 0$. The directional derivative of $E$ at $(a, r)$ in the direction of $(\delta a, 0)$ can be calculated as
\begin{align}
\delta E(a,r)(\delta a, 0) &= \int_0^1 \tr\left((\delta a)_t(a^Ta)^{-1}a_t^T\right)e^{-r}\sqrt{\det(a^Ta)}dt \\
&\hspace{.2in}
- \int_0^1\tr\left(a_t(a^Ta)^{-1}(\delta a)^Ta(a^Ta)^{-1}a_t^T\right) e^{-r}\sqrt{\det(a^Ta)}dt
\notag\\
&\hspace{.2in}
+ \frac12\int_0^1 \left(\tr\left(a_t(a^Ta)^{-1}a_t^T\right) + \lambda r_t^2\right)e^{-r}\delta\left(\sqrt{\det(a^Ta)}\right)dt.
\end{align}
Applying integration by parts, the first summand is
\begin{align}
& \int_0^1 \tr\left((\delta a)_t(a^Ta)^{-1}a_t^T\right)e^{-r}\sqrt{\det(a^Ta)}dt\\
&= \int_0^1\bigg[\tr\left((\delta a)(a^Ta)^{-1}(a^Ta)_t(a^Ta)^{-1}a_t^T\right)e^{-r}\sqrt{\det(a^Ta)}dt\\
&\hspace{.2in}
-\int_0^1 \tr\left((\delta a)(a^Ta)^{-1}a_{tt}^T\right)e^{-r}\sqrt{\det(a^Ta)}dt\\
&\hspace{.2in}
+\int_0^1 \tr\left((\delta a)(a^Ta)^{-1}a_t^T\right)r_te^{-r}\sqrt{\det(a^Ta)}dt\\
&\hspace{.2in}
-\int_0^1\tr\left((\delta a)(a^Ta)^{-1}a_t^T\right)\tr\left(a(a^Ta)^{-1}a_t^T\right)e^{-r}\sqrt{\det(a^Ta)}dt,
\end{align}
where we use the formulas that
\begin{align}
B^{-1}_t = -B^{-1}B_tB^{-1}\quad\text{and}\quad (\det B)_t = \tr(B_tB^{-1})\det(B)
\end{align}
for any smooth matrix function $B:\RR\to\on{GL}(m)$. In addition, we have in the third summand that
\begin{align}
\delta\left(\sqrt{\det(a^Ta)}\right) = \tr\left((\delta a)(a^Ta)^{-1}a^T\right)\sqrt{\det(a^Ta)}.
\end{align}
Reordering the matrices inside the traces, we obtain
\begin{align}
\delta E(a,r)(\delta a, 0) &= \int_0^1\tr\left(\mathcal{T}_1(a^Ta)^{-1}(\delta a)^T\right)e^{-r}\sqrt{\det(a^Ta)}dt,
\end{align}
where
\begin{align}
\mathcal{T}_1 = a_t(a^Ta)^{-1}(a^Ta)_t - a_{tt} + r_ta_t - \tr\left(a(a^Ta)^{-1}a_t^T\right)a_t\\
- a(a^Ta)^{-1}a_t^Ta_t + \frac12\left(\tr\left(a_t(a^Ta)^{-1}a_t^T\right) + \lambda r_t^2\right)a.
\end{align}

We also calculate the directional derivative of $E$ at $(a,r)$ in the direction of $(0, \delta r)$, given by
\begin{align}
\delta E(a,r)(0, \delta r) &= \int_0^1\lambda r_t(\delta r)_te^{-r}\sqrt{\det(a^Ta)}dt \\
&\hspace{.2in}
- \frac12\int_0^1\left(\tr\left(a_t(a^Ta)^{-1}a_t^T\right) + \lambda r_t^2\right)\delta re^{-r}\sqrt{\det(a^Ta)}dt.
\end{align}
Applying integration by parts, we compute the first summand of $\delta E(a,r)(0, \delta r)$
\begin{align}
\int_0^1 \lambda r_t(\delta r)_t e^{-r}\sqrt{\det(a^Ta)}dt &= -\int_0^1 \lambda r_{tt}(\delta r) e^{-r}\sqrt{\det(a^Ta)}dt\\
&\hspace{.2in}
+\int_0^1 \lambda r_t^2(\delta r) e^{-r}\sqrt{\det(a^Ta)}dt\\
&\hspace{.2in}
-\int_0^1 \lambda \tr\left(a(a^Ta)^{-1}a_t^T\right)r_t(\delta r) e^{-r}\sqrt{\det(a^Ta)}dt.
\end{align}
We then obtain
\begin{align}
\delta E(a,r)(0, \delta r) &= \int_0^1\lambda\left(\mathcal{T}_2\delta r\right) e^{-r}\sqrt{\det(a^Ta)}dt,
\end{align}
where
\begin{align}
\mathcal{T}_2 &= -r_{tt} + \frac12r_t^2 - \tr\left(a(a^Ta)^{-1}a_t^T\right)r_t - \frac{1}{2\lambda} \tr\left(a_t(a^Ta)^{-1}a_t^T\right) 
\end{align}
Therefore, the directional derivative of $E$ at $(a,r)$ in the direction of $(\delta a, \delta r)$ is
\begin{align}
\delta E(a,r)(\delta, \delta r) &= \int_0^1\left\langle\left(\mathcal{T}_1, \mathcal{T}_2\right), (\delta a, \delta r)\right\rangle_{(a,r)}dt.
\end{align}
The geodesic equation then follows since $(a(t), r(t))$ is a geodesic if and only if $\mathcal{T}_1=\mathcal{T}_2 = 0$.
\end{proof}

One can see that if $a$ is constant, i.e., $a_t = 0$, then the first geodesic equation in~\eqref{eq:geodesic.equations} implies $r_t = 0$ and thus $r$ is constant. On the other hand, if $r$ stays constant, i.e., $r_t = 0$, then the second geodesic equation in~\eqref{eq:geodesic.equations} leads to $a_t = 0$, meaning that $a$ is constant. As a result, all geodesics in $M_+(n,m)\times\RR$ with constant $a$ or $r$ must be trivial.

To solve the associated initial value problems of \eqref{eq:geodesic.equations}, we use a similar strategy as in \cite{bauer2021oneforms} for the generalized Ebin metric on the space of full-ranked one-forms. Denote by $a^+ = (a^Ta)^{-1}a^T$ be the Moore-Penrose inverse of $a$.
First, we give the following simpler form of the geodesic equation system~\eqref{eq:geodesic.equations}. 
\begin{lem}
Let $L = a_ta^+$. Then $(a, r)$ is a geodesic if and only if the following system of equations holds
\begin{align}\label{eq:geodesic.equations.L}
\begin{cases}
L_t + (\tr(L) - r_t)L + (L^TL - LL^T) -  \frac12\left(\tr(L^TL) + \lambda r_t^2\right)aa^+= 0\\[0.5em]
r_{tt} - \frac12 r_t^2 + \tr(L)r_t + \frac{1}{2\lambda}\tr(L^TL) = 0.
\end{cases}
\end{align}
\end{lem}
\begin{proof}
By direct computation, we have
\begin{align}
L_t &= (a_ta^+)_t = a_{tt}a^+ - a_t(a^Ta)^{-1}a_t^Taa^+ - L^2 + a_t(a^Ta)^{-1}a_t^T
\end{align}
The first equation in~\eqref{eq:geodesic.equations.L} can be obtained by inserting the expression of $a_{tt}$ in~\eqref{eq:geodesic.equations}. The second equation in~\eqref{eq:geodesic.equations.L} follows directly by translating
\begin{align}
\tr(L) = \tr(a_t(a^Ta)^{-1}a^T)\quad\text{and}\quad \tr(L^TL) = \tr(a_t(a^Ta)^{-1}a_t^T)
\end{align}
back into $r_{tt}$ in~\eqref{eq:geodesic.equations}.
\end{proof}

The solution of the system~\eqref{eq:geodesic.equations.L} can be solved following the lines of Freed-Groisser~\cite{freed1989basic} as in the case of the standard generalized Ebin metric. We have the following result, which in particular, provides immediately a solution to the geodesic initial value problem in the $r$-direction in our weighted setting. 

\begin{prop}\label{prop:geodesic.equations.taudelta}
Let $\tau = \tr(L) - r_t$ and $\delta = \tr(L^TL)+\lambda r_t^2$. Then $\tau$, $\delta$ and $r$ satisfy the following equations
\begin{align}\label{eq:geodesic.equations.taudelta}
\begin{cases}
\tau_t  + \tau^2 -\frac{1+m\lambda}{2\lambda}\delta = 0,\quad &\tau(0) = \tau_0 =\tr(L(0)) - r_t(0)\\[0.3em]
\delta_t  + \tau\delta = 0,\quad &\delta(0) = \delta_0 = \tr(L^T(0)L(0)) + \lambda r_t^2(0)\\[0.3em]
r_{tt} + \tau r_t + \frac{1}{2\lambda}\delta = 0,\quad &r_0 = r(0), r_t(0) = r_t(0).\\[0.3em]
\end{cases}
\end{align}
The solution of these equations is
\begin{align}\label{eq:geodesic.equations.taudelta.solutions}
\tau(t) &= \frac{f_t(t)}{f(t)},\quad\delta(t) = \frac{\delta_0}{f(t)},\\
r(t) &= r_0 - \frac{1}{1+m\lambda}\ln{f(t)} + \frac{\tau_0 + (1+m\lambda)r_t(0)}{1+m\lambda}s(t),
\end{align}
where 
\begin{align}
f(t) = \frac{(1+m\lambda)\delta_0}{4\lambda}t^2 + \tau_0t + 1\quad\text{and}\quad s(t) = \int_0^t\frac{1}{f(\sigma)}d\sigma.
\end{align}
\end{prop}
\begin{proof}
The last equation in~\eqref{eq:geodesic.equations.taudelta} is obtained by inserting the formulas of $\tau$ and $\delta$ into the last equation in~\eqref{eq:geodesic.equations.L}.
% , we compute
% \begin{align}
% r_{tt} - \frac12 r_t^2 + \tr(L)r_t + \frac{1}{2\lambda}\tr(L^TL) &= r_{tt} - r_t^2 + \tr(L)r_t + \frac{1}{2\lambda}\tr(L^TL) + \frac12 r_t^2 \\
% &= r_{tt} + \tau r_t + \frac{1}{2\lambda}\delta.
% \end{align}
We now use it to show the other two. Taking the trace of the first equation in~\eqref{eq:geodesic.equations.L} and using $\tr(L_t) = \tau_t+r_{tt}$, we have
\begin{align}
\tau_t + r_{tt} + \tau^2 + \tau r_t - \frac{m}{2}\delta = 0.
\end{align}
Substituting $r_{tt}$ from the last equation in~\eqref{eq:geodesic.equations.taudelta} into the equation above leads to the first equation in~\eqref{eq:geodesic.equations.taudelta}. To derive the second equation, multiplying the first equation in~\eqref{eq:geodesic.equations.L} on the left by $L^T$ and then taking its trace gives rise to
\begin{align}
\tr(L^TL_t) + \tau(\delta - \lambda r_t^2) - \frac{1}{2}\delta(\tau + r_t) = 0.
\end{align}
The second equation can then be obtained by inserting $\tr(L^TL_t)$ from the equation above into
\begin{align}
\delta_t &= 2\tr(L^TL_t) + 2\lambda r_tr_{tt} = 2\tr(L^TL_t) - 2\lambda \tau r_t^2 - r_t \delta.
\end{align}
Note that the first two equations in \eqref{eq:geodesic.equations.taudelta} form an analogous system as in the work of Freed-Groisser~\cite{freed1989basic}. We use the same trick to solve it. Write $\tau(t) = \frac{f_t(t)}{f(t)}$ with $f(0)=1$ and the first equation becomes
\begin{align}
f_{tt}(t) = \frac{1+m\lambda}{2\lambda}\delta(t)f(t), \quad f(0) = 1, f_t(0) = \tau(0) = \tau_0
\end{align}
and the second equation becomes $(\delta f)_t = 0$,
which can be solved to give $\delta(t) = \delta(0)/f(t)$. Therefore, $f_{tt}(t) = \frac{1+m\lambda}{2\lambda}\delta_0$ is constant. With $f(0) = 1$ and $f_t(0) = \tau_0$, we have the solution
\begin{align}\label{eq:scale.f}
f(t) = \frac{(1+m\lambda)\delta_0}{4\lambda}t^2 + \tau_0t + 1.
\end{align}
With explicit solutions for $\tau(t)$ and $\delta(t)$, the last equation in~\eqref{eq:geodesic.equations.taudelta} can be reformulated as
$(fr_{t})_t  = - \frac{\delta_0}{2\lambda}$ with initial condition $r_t(0)$ and $r(0)$.
Integrating it, we obtain
\begin{align}
r_{t}(t) = \frac{ -\delta_0t + 2\lambda r_t(0)}{2\lambda f}.
\end{align}
Differentiating $f(t)$ and then multiplying both sides by $\lambda$ yields
\begin{align}
\delta_0t  &= \frac{2\lambda f_t}{1+m\lambda} - \frac{2\lambda \tau_0}{1+m\lambda}.
\end{align}
Translating $\delta_0t$ back into $r_{t}(t)$ and integrating $r_t(t)$, we have
\begin{align}
r(t) &= r_0 - \frac{1}{1+m\lambda}\int_0^t\frac{f_t(\sigma)}{f(\sigma)}d\sigma + \frac{\tau_0 + (1+m\lambda)r_t(0)}{1+m\lambda}\int_0^t\frac{1}{f(\sigma)}d\sigma\\
&= r_0 - \frac{1}{1+m\lambda}\ln{f(t)} + \frac{\tau_0 + (1+m\lambda)r_t(0)}{1+m\lambda}s(t).
\end{align}
Formula~\eqref{eq:geodesic.equations.taudelta.solutions} follows.
\end{proof}

Next, we present an analytic formula for the solution of the geodesic initial value problem.

% \todoinline{verify the formula}
% \todoinline{the scalar gives the volume change in the unweighted case, so for the weighted case, intuitively, it should involve $e^{r-r_0}$}

\begin{thm}\label{thm:ODEsolution}
The solution of the geodesic equation~\eqref{eq:geodesic.equations} with initial conditions $(a(0), r(0))$ and $(a_t(0), r_t(0))$ is given by
\begin{align}\label{eq.geodesic.IVP}
\begin{cases}
    a(t) = \left(f(t)e^{r(t)-r(0)}\right)^{\frac{1}{m}}e^{-s(t)\omega_0}a(0)e^{s(t)P_0}\\[.3em]
    r(t) = r_0 - \frac{1}{1+m\lambda}\ln{f(t)} + \frac{\tau_0 + (1+m\lambda)r_t(0)}{1+m\lambda}s(t)
\end{cases}
\end{align}
where 
\begin{align}\label{eq.geodesic.IVP.parameters}
f(t) &= \frac{(1+m\lambda)\delta_0}{4\lambda}t^2 + \tau_0t + 1, \quad s(t) = \int_0^t\frac{d\sigma}{f(\sigma)}\\
\omega_0 &= L^T(0) - L(0),\quad P_0 = (a^T(0)a(0))^{-1}a_t(0)^Ta(0) - \frac{\tau_0+r_t(0)}{m}I_{m\times m}
\end{align}
and $I_{m\times m}$ is the $m\times m$ identity matrix.
% In particular, the change in the weighted volume element $q(t) = e^{-r}\sqrt{\det(a(t)^Ta(t))}$ is given by q(t) = $f(t)q(0).$
% % \begin{align}
% %    e^{-r(t)}\sqrt{a(t)^Ta(t)} = f(t)e^{-r(0)}\sqrt{a(0)^Ta(0)}
% % \end{align}
% \begin{align}
%    q(t) = f(t)q(0).
% \end{align}
\end{thm}
\begin{proof}
With solutions for $\tau$ and $\delta$ in hand, the first geodesic equation~\eqref{eq:geodesic.equations.L} becomes
\begin{align}
L_t + \frac{f_t}{f}L +& (L^TL - LL^T) - \frac{\delta_0}{2f}aa^+= 0.
\end{align}
This equation is the same as the one~\cite[A.6]{bauer2021oneforms} for the standard generalized Ebin metric with new explicit expressions of $f$ and $\delta$, and the subsequent derivation follows the same argument by considering the same equation~\cite[A.7]{bauer2021oneforms} of the traceless part $M(t) = L(t)-\frac{\tau +r_t}{m}aa^+$. We immediately have the geodesic equation in the $a$-direction given by
\begin{align}
a(t) = f(t)^{\frac{1}{m}}e^{-s(t)\omega_0}a(0)e^{s(t)P_0}  
\end{align}
where $f(t)$, $s(t)$, $\omega_0$ and $P_0$ are  as in \eqref{eq.geodesic.IVP.parameters}. The geodesic equation in the $r$-direction follows directly from Proposition~\ref{prop:geodesic.equations.taudelta}.
\end{proof}

We define $V(a, r) := e^{-r}\sqrt{\det(a^Ta)}$, which we call the weighted volume element. The following corollary follows immediately.
\begin{cor}
Let $(a(t), r(t))$ be the solution of the geodesic equation \eqref{eq:geodesic.equations} as in \eqref{eq.geodesic.IVP} and let $f(t)$ be as in \eqref{eq.geodesic.IVP.parameters}. The change in the induced weighted volume element is then given by
\begin{align}
 V(a(t), r(t)) = f(t)V(a(0), r(0)).
\end{align}
\end{cor}
\begin{proof}
Using the formula of $a(t)$, we calculate
\begin{align}
a(t)^Ta(t) = \left( f(t)e^{r(t) - r(0)} \right)^{\frac{2}{m}}e^{s(t)P_0^T}a(0)^Ta(0)e^{s(t)P_0}.
\end{align}
Note that $\det(e^A) = e^{\tr{A}}$ for any square matrix $A$ and $\tr(P_0) = 0$ is traceless. We obtain
\begin{align}
\det(a(t)^Ta(t)) = (f(t)e^{r(t) - r(0)})^2\det(a(0)^Ta(0)).
\end{align}
The result then follows.
\end{proof}

With the explicit geodesic formula, the following result then characterizes the incompleteness of the space $M_+(n,m)\times \RR$.

\begin{cor}\label{cor:geodesicincomplete}
Let $D = \frac{1+m\lambda}{4\lambda}\delta_0 - \frac{\tau^2_0}{4}$. Then $D\geq 0$, with equality if and only if there exists $c\in\RR$ such that
\begin{align}\label{eq:Dequals0}
a_t(0) = ca_0,\quad r_t(0) = -\frac{c}{\lambda}.
\end{align}
For any initial conditions $(a_0, r_0) = (a(0), r(0))$ and $(a_t(0), r_t(0))$, the geodesic then exists for all time $t\geq0$ if and only if condition \eqref{eq:Dequals0} does not hold for a negative $c<0$. Otherwise, the geodesic exists on $[0, T)$ for $T = \frac{2\lambda}{(1+\lambda m)\vert c\vert}$ with $a(t)$ reaching the zero matrix and $r(t)$ approaching infinity as $t\to T$.
\end{cor}

\begin{proof}
Let $L_0 = L(0)$. Recall that $\delta_0 = \tr\left(L_0^TL_0\right) + \lambda r_t^2(0)$ and $\tau_0 = \tr(L_0) - r_t(0)$. Denote by $L^{tf}_0 = L_0 - \frac{\tr(L_0)}{m}aa^+$ the traceless part of $L_0$. By calculation, we have
\begin{align}
    D &= \frac{1+m\lambda}{4\lambda}\left( \tr\left(L_0^TL_0\right) + \lambda r_t^2(0)\right) - \frac{1}{4}\left(\tr(L_0) - r_t(0)\right)^2\\
    &= \frac{1+m\lambda}{4\lambda} \tr\left((L^{tf}_0)^TL^{tf}_0)\right) + \frac{1}{4\lambda m}\left((\tr(L_0))^2 + (\lambda m r_t(0))^2  + 2\lambda m r_t(0)\tr(L_0)\right)\\
    &= \frac{1+m\lambda}{4\lambda} \tr\left((L^{tf}_0)^TL^{tf}_0)\right) + \frac{1}{4\lambda m}\left(\tr(L_0) + \lambda m r_t(0) \right)^2\geq 0.
\end{align}
The equality holds if and only if 
\begin{align}
    L^{tf}_0 = 0\quad\text{and}\quad \tr(L_0) + \lambda m r_t(0) = 0,
\end{align}
where the first condition implies that there is a number $c$ such that $L_0 = a_t(0)a_0^+ = ca_0a_0^+$, i.e., $a_t(0)=ca_0$, and thus $\tr(L_0) = cm$ and the second condition leads to $r_t(0) = -\frac{c}{\lambda}$.

If condition \eqref{eq:Dequals0} does not hold, then $D>0$ and therefore
\begin{align}
    f(t) = Dt^2 + (1+\frac{\tau_0}{2}t)^2,\quad s(t) = \frac{1}{\epsilon}\arctan\left(\frac{2\epsilon t}{2+\tau_0t}\right),\quad \epsilon = \sqrt{D}.
\end{align}
Thus $f(t)>0$ and $s(t)$ and $r(t)$ are well-defined for all $t>0$, i.e, the geodesic exists for all $t>0$. 

On the other hand, if condition \eqref{eq:Dequals0} holds, i.e., $a_t(0) = ca(0)$ and $r_t(0) = -\frac{c}{\lambda}$, then $\tau_0 = \frac{(1+\lambda m)c}{\lambda}$, $\omega_0 = 0$ and $P_0 = 0$, and we have
\begin{align}
    f(t) = \left(1 + \frac{(1+\lambda m)c}{2\lambda}t \right)^2,\quad s(t) = \frac{t}{1 + \frac{(1+\lambda m)c}{2\lambda}t}.
\end{align}
Hence $r(t) = r_0 - \frac{1}{1+m\lambda}\ln{f(t)}$, which approaches positive infinity at $T = \frac{2\lambda}{(1+\lambda m)\vert c\vert}$. In addition, one has $e^{r(t) - r_0} = f(t)^{\frac{-1}{1+m\lambda}}$, and thus $a(t) = f(t)^{\frac{\lambda}{1+m\lambda}}a_0$, which reaches the zero matrix at $T$. This completes the proof.
\end{proof}

% It follows directly from Corollary~\ref{cor:geodesicincomplete} that the space $M_+(n, m)\times \RR$ is geodesically incomplete.
One immediately has the following totally geodesic subspace.

\begin{cor}\label{cor:totallygeodesicsubspace.finite}
Let $(a_0, r_0)\in M_+(n, m)\times \RR$ be a fixed element. Then the space $\on{Scal}(q) := \{\left(qa_0, r_0 - \frac{1}{\lambda}\ln{q}\,\big\vert\, q\in\RR_+ \right) \}$ is a totally geodesic subspace of $M_+(n, m)\times \RR$ with respect to the metric \eqref{eq:metric.weightedmatrices}.
\end{cor}
\begin{proof}
The result is a direct consequence of the last paragraph of the proof of Corollary~\ref{cor:geodesicincomplete}.
\end{proof}

\subsection{The metric completion}

The space $M_+(n, m)\times \RR$ is geodesically incomplete following from Corollary \ref{cor:geodesicincomplete}, which, by the Hopf–Rinow theorem, implies its metric incompleteness.
% the space of weighted full-ranked one-forms $\Omega^1_+(M, \RR)\times C^{\infty}(M)$ is metrically and geodesically incomplete due to that the scaling of a weighted full-ranked one-form is totally geodesic.
In this section, we study the metric completion of $M_+(n, m)\times \RR$. We restrict ourselves to $n>m$ to keep the presentation simple, as the space $M_+(m,m) = \on{GL}(m)$ has two separate components, which have to be studied separately.

We denote by $\distnmw$ the Riemannian distance on $M_+(n,m)\times\RR$ induced by the Riemannian metric \eqref{eq:metric.weightedmatrices}, by taking the infimum of the lengths of piecewise $C^1$-path connecting two elements. Recall that the weighted volume element $V(a, r) = e^{-r}\sqrt{\det(a^Ta)}$.

We first give the following lemma.
\begin{lem}\label{lem:scaling}
For $\delta>0$, define $F_\delta:M_+(n,m)\times\RR\to M_+(n,m)\times\RR$ by $F_\delta(a, r) = \left(\delta a, r - \frac{1}{\lambda}\ln{\delta}\right)$. Let $(u, y), (v, z)\in T_{(a, r)}\left(M_+(n,m)\times\RR\right)$. Then 
\begin{align}
    \left\langle dF_\delta(u, y), dF_\delta(v, z) \right\rangle_{F_\delta(a, r)} = \delta^{m+\frac{1}{\lambda}}\left\langle (u, y), (v, z) \right\rangle_{(a, r)}.
\end{align}
\end{lem}
\begin{proof}
Note that the differential $dF_\delta(u, y) = (\delta u, y)$. We calculate
\begin{align}
    \left\langle dF_\delta(u, y), dF_\delta(v, z) \right\rangle_{F_\delta(a, r)}
    &= \left\langle (\delta u, y), (\delta v, z) \right\rangle_{F_\delta(a, r)}\\
    &= \left(\tr(u (a^Ta)^{-1}v^T) +\lambda yz \right)e^{ -r + \frac{1}{\lambda}\ln{\delta}}\delta^m\sqrt{\det\left(a^Ta\right)}\\
    &= \delta^{m+\frac{1}{\lambda}}\left(\tr(u (a^Ta)^{-1}v^T) +\lambda yz \right)e^{-r}\sqrt{\det\left(a^Ta\right)}\\
    & = \delta^{m+\frac{1}{\lambda}}\left\langle (u, y), (v, z) \right\rangle_{(a, r)}.
\end{align}
The statement is proved.
\end{proof}
We then derive the following upper and lower bounds for the geodesic distance $\distnmw$. 
\begin{lem}\label{lem:dist.upperbound}
Let $(a_1,r_1), (a_2, r_2)\in M_+(n,m)\times\RR$ with $n>m$. Then
\begin{align}
    \distnmw\left((a_1,r_1), (a_2, r_2)\right)\leq 2\sqrt{\frac{\lambda}{1+m\lambda}}\left(\sqrt{V(a_1,r_1)} + \sqrt{V(a_2, r_2)} \right).
\end{align}
\end{lem}
\begin{proof}
By Lemma~\ref{lem:scaling}, the map $F_\delta$ scales the metric by the scalar factor $\delta^{m+\frac{1}{\lambda}}$, and thus the corresponding geodesic distance scales by its square root. Given $\epsilon>0$, one can therefore choose $\delta>0$ sufficiently small such that $\distnmw\left(F_\delta(a_1, r_1), F_\delta(a_2, r_2)\right)<\epsilon$.

Now we consider the path from $(a_1, r_1)$ to $F_\delta(a_1,r_1)$ given by 
$$(a(t), r(t)) = \left((1-t)a_1, r_1 - \frac{1}{\lambda}\ln(1-t)\right),\quad t\in [0, 1-\delta].$$ 
Its derivative is $(a_t(t), r_t(t)) = (-a_1, \frac{1}{(1-t)\lambda})$. By direct calculation, we have
\begin{align}
    \tr(a_t(t)(a(t)^Ta(t))^{-1}a_t(t)^T) = \frac{1}{(1-t)^2}\tr(a_1(a_1^Ta_1)^{-1}a_1^T) = \frac{m}{(1-t)^2}
\end{align}
and the weighted volume element is
\begin{align}
    V(a(t), r(t)) &= e^{-r_1 + \frac{1}{\lambda}\ln{(1-t)}}(1-t)^m\sqrt{\det\left(a_1^Ta_1\right)}\\
    &= (1-t)^{m+\frac1\lambda}V(a_1, r_1).
\end{align}
We can now estimate the geodesic distance between $(a_1, r_1)$ and $F_\delta(a_1, r_1)$ using the path:
\begin{align}
    \distnmw\left((a_1, r_1), F_\delta(a_1, r_1)\right)&\leq\int_0^{1-\delta}\normw{(a_t(t), r_t(t))}_{(a(t),r(t))}dt\\
    &\leq\int_0^{1}\normw{(a_t(t), r_t(t))}_{(a(t),r(t))}dt\\
    &=\int_0^{1}\left(\left(\frac{m}{(1-t)^2} + \frac{1}{(1-t)^2\lambda} \right)V(a_t(t), r_t(t))\right)^{1/2}dt\\
    &=\sqrt{\frac{1+m\lambda}{\lambda}}\sqrt{V(a_1, r_1)}\int_0^{1}\left((1-t)^{\frac{1+ m\lambda}{2\lambda}-1}\right)dt\\
    % &= \sqrt{\frac{1+m\lambda}{\lambda}}\sqrt{V(a_1, r_1)}\frac{2\lambda}{1+m\lambda}\\
    &= 2\sqrt{\frac{\lambda}{1+m\lambda}}\sqrt{V(a_1, r_1)}. 
\end{align}
The same estimate holds for the geodesic distance between $(a_2, r_2)$ and $F_\delta(a_2, r_2)$. By the triangle inequality, we have
\begin{equation}
\begin{aligned}
\distnmw\left((a_1, r_1), (a_2, r_2)\right)\leq&\distnmw\left((a_1, r_1), F_\delta(a_1, r_1)\right) + \distnmw\left(F_\delta(a_1, r_1), F_\delta(a_2, r_2)\right)\\ 
&+ \distnmw\left(F_\delta(a_2, r_2), (a_2, r_2)\right)\\
\leq& 2\sqrt{\frac{\lambda}{1+m\lambda}}\left(\sqrt{V(a_1, r_1)} + \sqrt{V(a_2, r_2)}\right) + \epsilon.
\end{aligned}
\end{equation}
The result then follows.
\end{proof}

\begin{lem}\label{lem:dist.lowerbound}
Let $(a_1,r_1), (a_2, r_2)\in M_+(n,m)\times\RR$ with $n>m$. Then
\begin{align}
    \distnmw\left((a_1,r_1), (a_2, r_2)\right)\geq 2\sqrt{\frac{\lambda}{1+m\lambda}}\left\vert\sqrt{V(a_1,r_1)} - \sqrt{V(a_2, r_2)} \right\vert.
\end{align}
\end{lem}
\begin{proof}
Let $(a(t), r(t)), t\in[0,1]$ be a piecewise $C^1$-path connecting $(a_1, r_1)$ and $(a_2, r_2)$ and let $L(t) = a_t(t)a(t)^+$. For simplicity, we suppress the dependence on t and write $(a,r)$ for $(a(r), r(t))$. \textbf{}By the computation in the proof of Corollary~\ref{cor:geodesicincomplete}, the following inequality holds
\begin{align}
    (\tr(L) - r_t)^2\leq\frac{1+m\lambda}{\lambda}\left(\tr(L^TL) + \lambda r_t^2\right) = \frac{1+m\lambda}{\lambda}\left(\tr(a_t(a^Ta)^{-1}a_t^T) + \lambda r_t^2\right).
\end{align}
Note that $V(a,r) = e^{-r}\sqrt{\det(a^Ta)}$. Using formula $$\frac{d}{dt}\sqrt{\det(a^Ta)} = \tr(a_ta^+)\sqrt{\det(a^Ta)}= \tr(L)\sqrt{\det(a^Ta)},$$ we obtain
\begin{align}
    \frac{d}{dt}V(a,r) &= - e^{-r}\sqrt{\det(a^Ta)}r_t + e^{-r}\frac{d}{dt}\sqrt{\det(a^Ta)}\\
    &=(-r_t + \tr(L))V(a,r)\\
    &\leq\left(\frac{1+m\lambda}{\lambda}\left(\tr(a_t(a^Ta)^{-1}a_t^T) + \lambda r_t^2\right)\right)^{1/2}V(a,r)\\
    &=\sqrt{\frac{1+m\lambda}{\lambda}}\normw{(a_t, r_t)}_{(a,r)}\sqrt{V(a,r)}.
\end{align}
Thus, we can estimate
\begin{align}
    \sqrt{V(a_2,r_2)} - \sqrt{V(a_1, r_1)} &= \int_0^1\frac{d}{dt}\left(\sqrt{V(a,r)}\right)dt\\
    &= \frac{1}{2}\int_0^1V(a,r)^{-1/2}\frac{d}{dt}V(a,r)dt\\
    &\leq\frac12\sqrt{\frac{1+m\lambda}{\lambda}}\int_0^1\normw{(a_t, r_t)}_{(a,r)}dt\\
    &=\frac12\sqrt{\frac{1+m\lambda}{\lambda}}L((a,r)).
\end{align}
The result follows by exchanging $(a_1,r_1)$ and $(a_2, r_2)$ and taking the infimum of the length over all paths.
\end{proof}

Using these results, we are able to characterize the metric completion of the space $M_+(n,m)\times\RR$.

\begin{thm}\label{thm:metriccompletion.wmatrices}
Let $n>m$. The metric completion of the space $M_+(n,m)\times\RR$ with respect to the geodesic distance $d^w_{n\times m}$ is given by $\overline{M_+(n,m)\times\RR} = \left(M_+(n,m)\times\RR\right)\cup\{*\}$, where  $*$ is a single point that identifies all elements $(a,r)\in M(n,m)\times\RR$ with $\rank(a)<m$.
\end{thm}

\begin{proof}
Let $\{(a_k, r_k)\}$ be a Cauchy sequence with respect to the geodesic distance function $\distnmw$. By Lemma~\ref{lem:dist.lowerbound}, $\{\sqrt{V(a_k, r_k)}\}$ is Cauchy and therefore converges. Consequently, $\{V(a_k, r_k)\}$ is Cauchy and converges. First we consider the case that $V(a_k, r_k)\to 0$ as $k\to\infty$ and let $\{(b_k, s_k)\}$ be another Cauchy sequence with this property. By Lemma~\ref{lem:dist.upperbound}, we have $\distnmw((a_k, r_k), (b_k, s_k)) \to 0$. Hence, all such sequences are identified with one another in the metric completion.

It remains to consider the case that $V(a_k, r_k)\to V_{\infty}>0$ as $k\to\infty$. Let $\distnm$ be the geodesic distance on the space of full rank matrices $M_+(n,m)$ induced by the metric \eqref{eq:metric.matrices}. We will show that $(a_k, r_k)$ is Cauchy with respect to $\distnmw$ in this case implies that $r_k$ is Cauchy and converges in $\RR$, and $a_k$ is Cauchy with respect to $\distnm$ and converges to $M_+(n,m)$. The result then follows immediately.

Let $(a^{kl}(t), r^{kl}(t)), t\in[0,1]$ be a $C^1$-piecewise curve connecting $(a_k, r_k)$ and $(a_l, r_l)$ such that its length 
\begin{align}
    L((a^{kl}, r^{kl}))\leq 2\distnmw((a_k, r_k), (a_l, r_l)).
\end{align}
Applying the same estimate in the proof of Lemma~\ref{lem:dist.lowerbound}, we obtain
\begin{align}
\sqrt{V(a^{kl}(t), r^{kl}(t))} &\geq\sqrt{V(a_k, r_k)} - \frac12\sqrt{\frac{1+m\lambda}{\lambda}}L((a^{kl}, r^{kl}))\\
&\geq\sqrt{V(a_k, r_k)} - \sqrt{\frac{1+m\lambda}{\lambda}}\distnmw((a_k, r_k), (a_l, r_l)).
\end{align}
Note that $\distnmw((a_k, r_k), (a_l, r_l))\to 0$ and $\sqrt{V(a_k, r_k)}\to\sqrt{V_{\infty}}$ as $k, l\to\infty$. We can choose sufficiently large $k, l$ such that $\sqrt{V(a^{kl}(t), r^{kl}(t))} > \sqrt{V_{\infty}}/2$, i.e., $V(a^{kl}(t), r^{kl}(t)) > V_{\infty}/4$ is uniformly bounded below for all $t\in[0,1]$.

It then follows from the metric formula~\eqref{eq:metric.weightedmatrices} that 
\begin{align}
\abs{r^{kl}_t(t)} \leq \frac{\normw{(a^{kl}_t(t), r^{kl}_t(t))}_{(a^{kl}(t), r^{kl}(t))}}{\sqrt{\lambda V(a^{kl}(t), r^{kl}(t))}}\leq \frac{2}{\sqrt{\lambda V_{\infty}}}\normw{(a^{kl}_t(t), r^{kl}_t(t))}_{(a^{kl}(t), r^{kl}(t))}.
\end{align}
and thus
\begin{align}
\vert r_l-r_k\vert \leq \int_0^1 \vert r^{kl}_t(t)\vert dt &\leq \frac{2}{\sqrt{\lambda V_{\infty}}}\int_0^1\normw{(a^{kl}_t(t), r^{kl}_t(t))}_{(a^{kl}(t), r^{kl}(t))}dt\\
&= \frac{2}{\sqrt{\lambda V_{\infty}}} L((a^{kl}(t), r^{kl}(t))
\end{align}
Taking the infimum, we obtain
\begin{align}
\vert r_l-r_k\vert\leq \frac{2}{\sqrt{\lambda V_{\infty}}}\distnmw((a_k, r_k), (a_l, r_l)),
\end{align}
which implies that ${r_k}$ is Cauchy, and hence converges to some $r_{\infty}\in\RR$. Consequently, $r^{kl}(t)$ is bounded above, so there is $D>0$ such that $e^{r^{kl}(t)/2}\leq D$. Again, using the metric formula~\eqref{eq:metric.weightedmatrices}, we obtain
\begin{align}
e^{-r^{kl}(t)/2}\norm{a^{kl}_t(t)}\leq \normw{(a^{kl}_t(t), r^{kl}_t(t))}_{(a^{kl}(t), r^{kl}(t))}
\end{align}
We then have
\begin{align}
\distnm(a_l, a_k)\leq\int_0^1\norm{a^{kl}_t(t)}dt &\leq \int_0^1e^{r^{kl}(t)/2}\normw{(a^{kl}_t(t), r^{kl}_t(t))}_{(a^{kl}(t), r^{kl}(t))}dt\\
&\leq D\distnmw((a_k, r_k), (a_l, r_l)),
\end{align}
and thus ${a_k}$ is Cauchy with respect to the distance $\distnm$. Note that in this case, 
\begin{align}
\sqrt{\det{a_k^Ta_k}} = e^{r_k}V(a_k, r_k)\to e^{r_{\infty}}V_{\infty}>0.
\end{align}
As a result of \cite[Theorem 3.13]{bauer2021oneforms}, ${a_k}$ converges in $M_+(n,m)$.
\end{proof}

The distance $\distnmw$ naturally extends to a metric on the completion $\overline{M_+(n,m)\times\RR}$, which we again denote by $\distnmw$. Lemmas~\ref{lem:dist.upperbound} and \ref{lem:dist.lowerbound} continue to hold for elements in the metric completion. In particular, we have
\begin{align}\label{eq:distance2*}
\distnmw((a,r), *) = 2\sqrt{\frac{\lambda}{1+m\lambda}}\sqrt{V(a, r)}.   
\end{align}
By the computation in the proof of Lemma~\ref{lem:dist.upperbound}, one can see in fact that the curve $(a(t), r(t)) = \left(ta_1, r_1 - \frac{1}{\lambda}\ln t\right), t\in (0, 1]$ converges to $*$ as $t\to 0$, which realizes the distance between $(a,r)$ and $*$.

\section{The metric geometry of the space of weighted full-ranked one-forms}
\label{sec:metricgeometry.weightedOneforms}

We now turn to the infinite dimensional case and study the metric geometry of the space of weighted full-ranked one-forms equipped with the weighted generalized Ebin metric \eqref{eq:metric.OneForms.weighted}. We first give results on its geodesics, then show the distance equality under additional assumptions on the dimension and topology of fibers, and finally characterize its metric completion.

% The geodesic equation follows directly from the finite-dimensional equation studied in the previous section for the space of weighted full rank matrices. This also leads to the geodesic and metric incompleteness of the infinite-dimensional space. We then study the induced geodesic distance and its relation to the pointwise distance on the space of weighted matrices. We show the distance equality \eqref{eq:distanceequality} for arbitrary endpoints when $n\geq 2m+1$, and for endpoints in the same path component when $n\geq m+2$. We also give a counterexample in the case $n=m+1$, showing that the distance equality in general does not hold. Finally, using the distance equality, we characterize the metric completion of the space of weighted full-ranked one-forms.

\subsection{Geodesics}

The pointwise nature of our metric \eqref{eq:metric.OneForms.weighted} allows us to directly use our results on the space of weighted full rank matrices concerning geodesics.

\begin{thm}
    The geodesic equation of the weighted generalized Ebin metric on the space of weighted full-ranked one-forms decouples in space and time. For each $x\in M$, it is given by the ODE \eqref{eq:geodesic.equations} with explicit solution as presented in Theorem \ref{thm:ODEsolution}.
\end{thm}

In particular, we have the following result on totally geodesic subspace, which immediately gives rise to the geodesic and metric incompleteness of the weighted generalized Ebin metric \eqref{eq:metric.OneForms.weighted}.
\begin{cor}\label{cor:totallygeodesicsubspace.infinite}
Let $(\alpha_0, \rho_0)\in\Omega^{1,w}_+(M,\RR^n)$ be a fixed element. Then the one-dimensional space $\mathcal{S}(\alpha_0, \rho_0) := \{\left(q\alpha_0, \rho_0 - \frac{1}{\lambda}\ln{q}\,\big\vert\, q\in\RR_+ \right) \}$ is a totally geodesic subspace of $\Omega^{1,w}_+(M,\RR^n)$ with respect to the weighted generalized Ebin metric \eqref{eq:metric.OneForms.weighted}.
\end{cor}
\begin{proof}
    Using the pointwise nature of the metric \eqref{eq:metric.OneForms.weighted}, the result follows immediately from Corollary \ref{cor:totallygeodesicsubspace.finite} by choosing an orthonormal basis of $T_xM$ and a standard basis for $\RR^n$.
\end{proof}

% \todoinline{say that the geodesic formulas works by the pointwise nature, the space is not geodesically complete, mention one can use the distance equality to determine the metric completion of this infinite manifold.}
% \subsection{invariance property (Maybe Sec2)}

% \subsection{product structure? (Maybe Sec2)}

\subsection{Geodesic distance}

In the infinite-dimensional case, the geodesic distance induced by a Riemannian metric can be degenerate and fails to separate points, see e.g. \cite{eliashberg1993biinvariant,michor2005vanishing,bauer2013geodesic,bauer2018vanishing}. This is in contrast to the finite dimensional case, where any Riemannian metric induces a non-degenerate geodesic distance on the underlying manifold. In this section, we study the geodesic distance on the space of weighted full-ranked one-forms induced by the weighted generalized Ebin metric \eqref{eq:metric.OneForms.weighted}, showing its non-degeneracy and establishing its relation to the integral of the squared pointwise distances on the space of weighted full rank matrices.

% In this section, we show that the geodesic distance induced by the weighted generalized Ebin metric is nondegenerate. We then study its relation to the integral of the squared pointwise distances and determine the conditions under which the corresponding distance equality holds.
Denote by $d^w$ the geodesic distance on the space of the weighted full-ranked one-forms $\wOm$ induced by the weighted generalized Ebin metric \eqref{eq:metric.OneForms.weighted}, and by $d^w_x$ the geodesic distance on each fiber $(\RR^n\otimes T^*_xM)_+\times\RR$ induced by the fiber metric \eqref{eq:metric.OneForms.weighted.g0} for $x\in M$.
We immediately obtain the following lower bound for the geodesic distance on the infinite dimensional space $\wOm$.
\begin{thm}
Let $(\alpha_1, \rho_1), (\alpha_2, \rho_2)\in\Omega^{1,w}_+(M,\RR^n)$ be two weighted full-ranked one-forms. Then the geodesic distance satisfies
\begin{align}\label{eq:distanceequalitylower}
    d^w\left((\alpha_1, \rho_1), (\alpha_2, \rho_2)\right) ^2 \geq \int_M d^w_x\left((\alpha_1, \rho_1)(x), (\alpha_2, \rho_2)(x)\right)^2 d\mu_{g_0}.
\end{align}
\end{thm}
\begin{proof}
The proof of this inequality is the same as in \cite[Theorem 4.5]{bauer2021oneforms} and \cite[Theorem 2.1]{clarke2013geodesics}.
\end{proof}

For the Ebin metric on the space of all Riemannian metrics, the analogue of the inequality \eqref{eq:distanceequalitylower} is actually an equality \cite{clarke2013geodesics,cavallucci2023metric}. Analogous results have been given for the generalized Ebin metric on the space of full-ranked one-forms in \cite{cavallucci2023metric}. However, the distance equality does not hold in full generality, and the argument indeed requires additional assumptions on the dimension and the topology of the fibers. Next, we make these conditions explicit for the weighted generalized Ebin metric on the space of weighted full-ranked one-forms. We show that the equality holds for arbitrary endpoints only when $n\geq 2m+1$, and remains valid for $n\geq m+2$ if the two endpoints lie in the same path component of the space of weighted full-ranked one-forms. In the case that $n=m+1$, we provide one explicit counterexample for which the left-hand side of \eqref{eq:distanceequalitylower} is strictly greater than the right-hand side even when the endpoints can be connected by a smooth path in the space of full-ranked one-forms, and thus the distance equality fails. The same argument can also be applied to the unweighted case.

% it has been shown that the induced geodesic distance is non-degenerate and its square is equal to the integral of the squared pointwise distances on the corresponding space of positive definite symmetric matrices \cite{clarke2013geodesics, cavallucci2022}. In this section, we make these conditions explicit for the weighted generalized Ebin metric on the space of weighted full-ranked one-forms, and also provide one counterexample in the case $n=m+1$. 

% It has been shown for the Ebin metric that   maybe say that our previous paper is not sufficient 

Before stating our results, we recall the Stiefel manfold $V_m(\RR^n)$, which consists of all orthonormal $m$-frames in $\RR^n$. It can be identified with the smooth submanifold of the space of full rank matrices $M_+(n,m)$ given by
\begin{align}
    V_k(\RR^n) = \{a\in M_+(n,m)\,\vert\,a^Ta = I_m\}.
\end{align}
Using the Stiefel manifold, we are able to understand the topology of the fiber $(\RR^n\otimes T_x^*M)_+$, which is essential in our proof of the distance equality. 

We first have the following lemmas.

% the Stiefel manifold is $(n-m-1)$-connected \cite{}.

\begin{lem}\label{lem:fiber.simplyconnected}
If $n\geq m+2$, then the fiber $(\RR^n\otimes T_x^*M)_+$ is simply connected.
\end{lem}
\begin{proof}
It suffices to work on the space of full rank matrices $M_+(n,m)$ since it can be identified with the fiber $(\RR^n\otimes T_x^*M)_+$ by choosing a basis of $T_xM$.

Let $a\in M_+(n,m)$. Define $H(a,s) = a(a^Ta)^{-s/2}$ with $s\in[0,1]$, which is a map from $M_+(n,m)\times[0,1]\to M_+(n,m)$. Note that $H(a,0) = a$, $H(a,1) = a(a^Ta)^{-1/2}\in V_m(\RR^n)$ and $H(a,s) = a$ for all $s$ if $a\in V_m(\RR^n)$. The map $H$ is a deformation retraction of $M_+(n,m)$ onto $V_m(\RR^n)$. Therefore, their fundamental groups are isometric, i.e., $\pi_1(M_+(n,m))\cong \pi_1(V_m(\RR^n))$. The result then follows from the fact that the Stiefel manifold $V_m(\RR^n)$ is $(n\!-\!m\!-\!1)$-connected and $n\geq m+2$.
\end{proof}

\begin{lem}\label{lem:existense.smoothpath}
If $n\geq 2m+1$, then any two weighted full-ranked one-forms can be connected by a smooth path in $\Omega^{1,w}_+(M,\RR^n)$.
\end{lem}
\begin{proof}
Let $(\alpha_1, \rho_1)$ and $(\alpha_2, \rho_2)$ be two weighted full-ranked one-forms. Note that the linear path between $\rho_1$ and $\rho_2$ stays in $C^{\infty}(M)$. It remains to construct a smooth curve connecting $\alpha_1$ and $\alpha_2$ in the space of full-ranked one-forms $\Omega_+(M,\RR^n)$.

We denote by $\Sigma_r\subset\RR^n\otimes T^*M$ the subset of elements of rank $r$, where $r=0,\ldots, m-1$. At each $x\in M$, its fiber is 
\begin{align}
    (\Sigma_r)_x = \{A\in \RR^n\otimes T^*_xM\,\vert\, \rank(A) = r\}
\end{align}
which, under a localization of $\RR^n\otimes T^*M$, can be identified with the rank-$r$ stratum of the matrix space $M(n,m)$ with codimension $\on{codim}\Sigma_r = (n-r)(m-r)$. If $n\geq 2m+1$, we have $\on{codim}\Sigma_r = (n-r)(m-r) \geq m+2$ for all $r=0,\ldots,m\!-\!1$ with equality when $r = m\!-\!1$.

Since $M$ is compact, there exist finitely many smooth sections $\sigma_1, \ldots,\sigma_N$ of $\RR^n\otimes T^*M$, which at each $x\in M$ spans the fiber $\RR^n\otimes T^*_xM$. Let $s=(s_1,s_2,\ldots,s_N)\in\RR^N$. We define a map $F: ((0,1)\times M)\times\RR^N\to \RR^n\otimes T^*M$ with $F(t, x, s) = F_s(t,x)$, where $F_s:(0,1)\times M\to\RR^n\otimes T^*M$ is given by
\begin{align}\label{eq:F_s}
    F_s(t,x) = (1-t)\alpha_1(x) + t\alpha_2(x) + t(1-t)\sum_{i=1}^Ns_i\sigma_i(x).
\end{align}
For each $s\in\RR^N$, $F_s(t,\cdot)$ defines a smooth curve connecting $\alpha_1$ and $\alpha_2$ when extended to $t\in[0,1]$. We show next that this map $F$ is transverse to every $\Sigma_r$ with $r = 1,\ldots, m\!-\!1$. In fact, let $\varphi: (\RR^n\otimes T^*M)\vert_{U}\to U\times M(n,m)$ be a local trivialization. Then we have $(\varphi\circ F)(t,x,s) = (x, A(t,x,s))$ with $A$ being a map from $((0,1)\times U)\times\RR^N\to M(n,m)$. Its differential is of the form
\begin{align}
    d(\varphi\circ F)_{(t, x, s)}\left(\tau, h, b\right) &= \left(h, dA_{(t, x, s)}(\tau, h, b)\right)\\
    &=\left(h, dA(\cdot,x,s)_{t}(\tau) + dA(t,\cdot,s)_{x}(h) + dA(t,x,\cdot)_{s}(b)\right).
\end{align}
In particular, we have
\begin{align}
    d(A(t,x,\cdot))_{s}(b) = t(1-t)\sum_{i=1}^Nb_i\varphi_x(\sigma_i(x)),
\end{align}
which spans $M(n,m)$ since $\{\sigma_i, i=1,\ldots,N\}$ spans the fiber.
Hence the image of $T_{(t,x,s)}((0,1)\times U\times\RR^N)$ under $d(\varphi\circ F)_{(t, x, s)}$ spans $T_{(\varphi\circ F)(t,x,s)}(U\times M(n,m))$, i.e, $F$ is transverse to every $\Sigma_r$. Now by the parametric transversality theorem \cite[Theorem 6.35]{lee2003introduction}, for almost every $s\in\RR^N$, the map $F_s$ is transverse to each $\Sigma_r$, and its preimage $F_s^{-1}(\Sigma_r)$, by Theorem~\cite[Theorem 6.30]{lee2003introduction}, is an embedded submanifold of $(0,1)\times M$ with $\on{codim}(F_s^{-1}(\Sigma_r)) = \on{codim}\Sigma_r \geq m+2 > m+1 = \on{dim}((0,1)\times M)$. However, such submanifold $F_s^{-1}(\Sigma_r)$ does not exist and thus $F_s^{-1}(\Sigma_r)=\emptyset$ for almost every $s\in\RR^N$ and for every $r< m$. For such $s$, $F_s(t, x)$ remains full-ranked for all $t\in(0,1)$. Extending $F_s(t,\cdot)$ to $t\in[0,1]$, together with the linear path between $\rho_1$ and $\rho_2$, then gives a smooth curve connecting $(\alpha_1, \rho_1)$ and $(\alpha_2, \rho_2)$ in the space of weighted full-ranked one-forms $\Omega^{1,w}_+(M,\RR^n)$.
\end{proof}

Based on the preceding lemmas, we now give the following results on the distance equality.

\begin{thm}\label{thm:distancequality}
Let $n\geq 2m+1$. Given any $(\alpha_1, \rho_1), (\alpha_2, \rho_2)\in\Omega^{1,w}_+(M,\RR^n)$, the following distance equality holds
\begin{align}\label{eq:distanceequality}
    d^w\!\left((\alpha_1, \rho_1), (\alpha_2, \rho_2)\right)^2 = \int_M d^w_x\left((\alpha_1, \rho_1)(x), (\alpha_2, \rho_2)(x)\right)^2 d\mu_{g_0}.
\end{align}
\end{thm}
\begin{proof}
Denote by $\Theta(t), t\in[0,1]$ the curve in the space of weighted one forms $\Omega^{1,w}_+(M,\RR^n)$ connecting $(\alpha_1, \rho_1)$ and $(\alpha_2, \rho_2)$, which exists by Lemma \ref{lem:existense.smoothpath}.

Let $x_0\in M$ and let $\epsilon>0$ be arbitrarily small. By the definition of the geodesic distance $d^w_x$, we can always choose a path $c_{x_0}(t), 0\leq t\leq 1$ in the fiber $(\RR^n\otimes T_{x_0}^*M)_+\times\RR$ connecting $(\alpha_1, \rho_1)(x_0)$ and $ (\alpha_2, \rho_2)(x_0)$ parametrized proportionally to the $\langle\cdot,\cdot\rangle^w$-arc length such that its energy can be arbitrarily close to the squared fiber geodesic distance, i.e.,
\begin{align}\label{eq:energy.estimate.fiber}
E_{x_0}(c_{x_0}) &= \int_0^1\!\left\langle\frac{d}{dt}c_{x_0}(t),\frac{d}{dt}c_{x_0}(t)\right\rangle^w_{c_{x_0}(t)}\!dt 
\leq d^w_x\left((\alpha_1, \rho_1)(x_0), (\alpha_2, \rho_2)(x_0)\right)^2 + \epsilon.
\end{align}
Here we denote by $E_{x}$ the energy of the fiber path with respect to the fiber metric \eqref{eq:metric.OneForms.weighted.g0}.
Since each fiber is simply connected by Lemma \ref{lem:fiber.simplyconnected}, there is a homotopy $H_{x_0}(t, s)$ with $H_{x_0}(t, 0) = \Theta(t)(x_0)$ and $H_{x_0}(t, 1) = c_{x_0}(t)$. Note that the space of full-ranked one forms is open. This homotopy can be extended under a local trivialization to a neighborhood $U_{x_0}$ of $x_0$. Denote by $H_{x_0}(t, x, s)$ the resulting homotopy. Then $H_{x_0}(t, x_0, s)$ agrees with $H_{x_0}(t, s)$ at $x = x_0$ and varies smoothly with $x\in U_{x_0}$. It remains of full-ranked  with $H_{x_0}(t, x, 0) = \Theta(t)(x)$ and $H_{x_0}(t, x, 1) = c_x(t)$ for some $c_x(t)$ satisfying
% the estimate \eqref{eq:energy.estimate.fiber}. 
\begin{align}\label{eq:energy.estimate.fiber}
E_{x}(c_{x}) \leq d^w_x((\alpha_1, \rho_1)(x), (\alpha_2, \rho_2)(x))^2 + 2\epsilon.
\end{align}
%here E_x and d_x both continuous defined and thus the extension E_x - d_x \leq E_x - E_{x_0} + E_{x_0} - d_x0 + d_x0 - d_x \leq 2\espilon 

By the compactness of $M$, we choose a finite cover $\{U_1, U_2,\ldots, U_l\}$ of $M$ with such homotopy $H_{i}(t, x, s)$ defined on each $U_i$ for $i=1,\ldots, l$. We then choose compact $F_i\subset U_i\backslash\bigcup\limits_{j<i}U_j$ such that these sets $\{F_i\}$ are pairwise disjoint and the measure $\mu_{g_0}(M\backslash\bigcup\limits_{i=1}^l F_i)\leq\epsilon$. Since $F_i$ and $K_i = \left(M\backslash U_i \right)\bigcup\limits_{j\neq i} F_j$ are disjoint compact sets, there are disjoint open sets $\{Z_i\}$ such that
\begin{align}
F_i\subset Z_i\subset \overline{Z}_i\subset M\backslash K_i\subset U_i.
\end{align}

Now for each $i$, we take a cutoff function $h_i\in C^{\infty}(M)$ with $h_i(x) = 1$ on $F_i$ and $\on{supp}(h_i)\subset Z_i$, and let
\begin{align}
\hat\Theta(t)(x) = \begin{cases}
    H_i(t, x, h_i(x)) & x\in Z_i\\[.2em]
    \Theta(t)(x)& x\notin\bigcup\limits_{i=1}^l Z_i,
\end{cases}
\end{align} 
which defines a curve $\hat\Theta(t)$ connecting the two weighted full-ranked one-forms $(\alpha_1, \rho_1)$ and $(\alpha_2,\rho_2)$. Since the cutoff function $h_i$ vanishes near the boundary of $Z_i$, the curve $\hat\Theta(t)(x)$ is smooth with $x\in M$ for each $t$, and stays in the space of weighted full-ranked one-forms. 

For $x\in F_i$, we have $h_i(x) = 1$ and then $\hat\Theta(t)(x) = H_i(t, x, 1) = c_x(t)$. Hence, the energy
\begin{align}
E_x(\hat\Theta(\cdot)(x)) = E_x(c_x) \leq d^w_x((\alpha_1, \rho_1)(x), (\alpha_2, \rho_2)(x))^2 + 2\epsilon,\quad x\in F_i.
\end{align}
Moreover, there is a constant $C>0$ such that $E_x(\hat\Theta(t)(x))\leq C$ uniformly for all $x\in M$ since $M$ is compact. Using Fubini's theorem, we thus estimate the energy of the curve $\hat\Theta(t)(x)$ connecting $(\alpha_1, \rho_1)$ and $(\alpha_2,\rho_2)$ with respect to the weighted generalized Ebin metric \eqref{eq:metric.OneForms.weighted} as follows
\begin{align}
E(\hat\Theta) 
% &= \int_0^1G^w_{\hat\Theta}\left(\frac{d}{dt}\hat\Theta(t,\cdot), \frac{d}{dt}\hat\Theta(t,\cdot)\right)dt\\
% &=\int_0^1\int_M\left\langle \frac{d}{dt}\hat\Theta(t)(x), \frac{d}{dt}\hat\Theta(t)(x)\right\rangle_{\hat\Theta(t)(x)}d\mu_{g_0}dt\\
% &=\int_M\int_0^1\left\langle \frac{d}{dt}\hat\Theta(t)(x), \frac{d}{dt}\hat\Theta(t)(x)\right\rangle_{\hat\Theta(t)(x)}dtdx\\
&=\int_ME_x(\hat\Theta(\cdot)(x))d\mu_{g_0}\\
&=\sum_1^N\int_{F_i}E_x(\hat\Theta(\cdot)(x))d\mu_{g_0} + \int_{M\backslash\cup F_i}E_x(\hat\Theta(\cdot)(x))d\mu_{g_0}\\
&\leq\int_M d^w_x((\alpha_1, \rho_1)(x), (\alpha_2, \rho_2)(x))^2d\mu_{g_0} + 2\epsilon\mu_{g_0}(M) + C\epsilon.
\end{align}
By the Cauchy--Schwarz inequality, we also have
\begin{align}
d^w\left((\alpha_1, \rho_1), (\alpha_2, \rho_2)\right)^2\leq L(\hat{\Theta})^2\leq E(\hat\Theta).
\end{align}
The following inequality can therefore be obtained by taking $\epsilon\to 0$
\begin{align}
d^w\left((\alpha_1, \rho_1), (\alpha_2, \rho_2)\right)^2\leq \int_M d^w_x((\alpha_1, \rho_1)(x), (\alpha_2, \rho_2)(x))^2d\mu_{g_0},
\end{align}
which proves the result.
\end{proof}

In Theorem \ref{thm:distancequality} and Lemma \ref{lem:existense.smoothpath}, we assume that $n\geq 2m+1$ and then the transversality argument ensures the existence of a smooth path in the space of weighted full-ranked one-forms connecting any two elements. 
% In addition, each fiber $(\RR^n\otimes T_x^*M)_+$ is simply connected, which ensures the existence of the homotopy used in the proof of the distance equality.
% although  
In the case that $m+1\leq n < 2m+1$, we have for the map $F_s$ and $\Sigma_{m-1}$ defined in the proof of Lemma~\ref{lem:existense.smoothpath} that
\begin{align}
    \on{codim}F_s^{-1}(\Sigma_{m-1}) = \on{codim} \Sigma_{m-1} = n - m +1\leq m+1 = \dim([0,1]\times M).
\end{align}
Thus $F_s^{-1}(\Sigma_{m-1})$ is either empty or a submanifold of dimension $(m+1) - (n - m +1) = 2m-n\geq 0$. As a result, a path connecting two weighted full-ranked one-forms may not be able to avoid the singular set $\Sigma_{m-1}$. However, we still have the following result.

% \todoinline{Maybe include one specific example no curves connecting two given one-forms?}

% \begin{thm}
%     Let $n\geq m+2$. Given two weighted full-ranked one-forms, if they can be connected by a path in the space of weighted full-ranked one-forms, then the distance equality \eqref{eq:distanceequality} holds.
% \end{thm}
\begin{thm}\label{thm:distancequality.weak}
    Let $n\geq m+2$. The distance equality \eqref{eq:distanceequality} holds on each path-component of the space of weighted full-ranked one-forms.
\end{thm}
\begin{proof}
    We only need to show the case when $m+2\leq n < 2m+1$. By Lemma~\ref{lem:fiber.simplyconnected}, each fiber $(\RR^n\otimes T_x^*M)_+$ for $x\in M$ is simply connected when $n\geq m+2$. Suppose that two weighted full-ranked one-forms can be connected by a path that stays in the space of weighted full-ranked one-forms. The simple connectedness of the fiber then ensures the existence of the required homotopy between this path and the pointwise nearly minimizing paths in the proof of Theorem \ref{thm:distancequality}.
    The distance equality \eqref{eq:distanceequality} then follows from the same argument. 
\end{proof}

The only case left is $n = m+1$. The space of full rank matrices $M_+(m+1, m)$ deformation retracts onto the Stiefel manifold $V_m(\RR^{m+1})$, which is known to be diffeomorphic to the special orthogonal group, i.e.,
\begin{align}
    M_+(m+1, m)\simeq V_m(\RR^{m+1})\cong\SO(m+1).
\end{align}
The special orthogonal group $\SO(m+1)$, however, is not simply connected. For instance, $\pi_1(\SO(2)) = \ZZ$  and $\pi_1(\SO(m+1))=\ZZ_2$ for $m>1$. Since $\pi_1(M_+(m+1,m))\cong \pi_1(\SO(m+1))$, two paths in the fiber $(\RR^n\otimes T_x^*M)_+$ for $x\in M$ need not be homotopic relative to their endpoints. This in fact leads to counterexamples to the distance equality \eqref{eq:distanceequality}. 

In the following, we give one such counterexample in the case that $n\!=\!2$ and $m\!=\!1$. With an explicit formula for the fiber geodesic distance arising from the cone structure of the fiber \cite{bridson2013metric}, we are able to directly compare the left- and right-hand sides of the distance equality \eqref{eq:distanceequality}. 
% Similar examples can be constructed for the general cases $n=m+1$ with $m>1$. 

\begin{example}\label{ex.couterexample}
Let $M=[0,1]$ with $m=1$ and $n=2$, and for simplicity, we take $\lambda=1$. In this case, we have $M_+(2,1) = \RR^2\backslash\{0\}\simeq S^1$ with nontrivial fundamental group $\pi_1(M_+(2,1))\cong\pi_1(S^1) = \ZZ$. The Riemannian metric \eqref{eq:metric.weightedmatrices} on the space $M_+(2,1)\times\RR$ becomes
\begin{align}\label{eq:ex.metric.1}
  \langle(u,y),(u,y)\rangle^w_{(a,r)} = e^{-r}\left(\frac{\norm{u}^2}{\norm{a}}+\norm{a}y^2\right),
\end{align}
where $\norm{\cdot}$ denotes the Euclidean norm. The corresponding weighted generalized Ebin metric on $\Omega^1_+(M,\RR^2)\times C^{\infty}(M)$ is the integral over $M$ of this inner product.
Writing in polar coordinates $a =R\begin{pmatrix}
    \cos\theta\\ \sin\theta
\end{pmatrix}$, the metric \eqref{eq:ex.metric.1} can be rewritten as 
\begin{align}\label{eq:ex.metric.2}
    e^{-r}\left(\frac{dR^2 + R^2d\theta^2}{R}+ Rdr^2\right)
\end{align}
Here and below, we write the corresponding Riemannian metrics in tensor form, which makes the underlying cone structure of the space clearer later.
Set $A = 2\sqrt{R}$ and $\phi = \theta/2 $. This then gives a Riemannian metric
\begin{align}\label{eq:ex.metric.3}
    e^{-r}\left(dA^2 + A^2d\phi^2 + \frac{A^2}{4}dr^2 \right).
\end{align}
The change of variables, in fact, defines a two-sheeted covering of $M_+(2,1)\times\RR$ via the map
% $F: \RR_+\times\RR/2\pi\ZZ\to \RR_+\times\RR/2\pi\ZZ$ defined by 
\begin{align}
    F: \left(A\begin{pmatrix}
    \cos\phi\\ \sin\phi
\end{pmatrix}, r\right) \to \left(\frac{A^2}{4}\begin{pmatrix}
    \cos 2\phi \\ \sin 2\phi
\end{pmatrix}, r \right),
\end{align}
which maps $\phi$ and $\phi + \pi$ to the same element. The pullback of the Riemannian metric \eqref{eq:ex.metric.1} under this map $F$ is exactly the metric \eqref{eq:ex.metric.3}.

To see the cone structure, we let $B = \frac{1}{\sqrt{2}}Ae^{-r/2}$, $\psi = \sqrt{2}\phi$ and $\xi = \ln A + r/2$. Since $\phi$ has period $2\pi$, $\psi$ has period $2\sqrt{2}\pi$. The pullback metric \eqref{eq:ex.metric.3} then gives rise to a cone metric
\begin{align}\label{eq:ex.metric.cone}
    dB^2 + B^2(d\psi^2 + d\xi^2)
\end{align}
defined on the Riemannian cone $C((\RR/2\sqrt{2}\pi\ZZ)\times\RR)$, which can also be thought of as a two-sheeted covering space of $M_+(2,1)\times\RR$. Under this covering map, $\psi$ and $\psi+\sqrt{2}\pi$ have the same image.
% The changes of variables, in fact, define a two-sheeted covering of the space $M_+(2,1)\times\RR$ via the map
% \begin{align}
%     F: \left(A\begin{pmatrix}
%     \cos\phi\\ \sin\phi
% \end{pmatrix}, r\right) \to \left(\frac{A^2}{4}\begin{pmatrix}
%     \cos 2\phi \\ \sin 2\phi
% \end{pmatrix}, r \right),
% \end{align}
Given two points $P = (B_1, \psi_1, \xi_1)$ and $Q = (B_2, \psi_2, \xi_2)$ in the cone $C((\RR/2\sqrt{2}\pi\ZZ)\times\RR)$, the squared cone distance with respect to the cone metric \eqref{eq:ex.metric.cone} then is given by
\begin{align}\label{eq:ex.conedistance}
    d^c(P, Q)^2 = B_1^2 + B_2^2 - 2B_1B_2\cos(\min\{\pi, \kappa\}),
\end{align}
where $\kappa^2 = \min_{k\in{\ZZ}}(\psi_1 - \psi_2 + 2\sqrt{2}\pi k)^2 + (\xi_1 - \xi_2)^2$, see e.g. \cite{bridson2013metric}.

We now consider two explicit weighted full-ranked one-forms $(\alpha_1,0), (\alpha_2,0)\in\Omega^1(M, \RR^2)\times C^{\infty}(M)$ with
\begin{align}
    \alpha_1(x) = \begin{pmatrix}
        1\\ 0
    \end{pmatrix}dx\quad\text{and}\quad\alpha_2(x) = \begin{pmatrix}
        \cos(2\pi x)\\ \sin(2\pi x)
    \end{pmatrix}dx.
\end{align}
For each $x\in M$, we let $P = \left(\sqrt{2}, 0, \ln 2\right)$ be a lift of $(\alpha_1(x),0)$ in the cone. There are then two possible lifts of  $(\alpha_2(x),0)$ in the cone that can be computed directly as
\begin{align}
       Q_+(x) = \left(\sqrt{2}, \sqrt{2}\pi x, \ln 2\right)\quad\text{and}\quad Q_-(x) = \left(\sqrt{2}, -\sqrt{2}\pi(1\!-\!x), \ln 2\right)
\end{align}
Following from the cone distance formula \eqref{eq:ex.conedistance}, we compute
\begin{align}
    d^c\left(P, Q_+(x)\right)^2 = \begin{cases}
        4-4\cos\left(\sqrt{2}\pi x\right) & 0\leq x\leq 1/\sqrt{2}\\
        8 & 1/\sqrt{2}< x\leq 1.
    \end{cases}
\end{align}
and
\begin{align}
    d^c\left(P, Q_-(x)\right)^2 = \begin{cases}
        8 & 0\leq x\leq 1-1/\sqrt{2}\\
        4-4\cos\left(\sqrt{2}\pi (1-x)\right) & 1- 1/\sqrt{2}< x\leq 1.
    \end{cases}
\end{align}

To obtain a lower bound for the squared induced geodesic distance with respect to the weighted generalized Ebin metric, we let $\Theta(t), t\in[0,1]$ be a curve in the space $\Omega^{1,w}_+(M, \RR^2)$ connecting $\Theta(0)(x) = (\alpha_1(x),0)$ and $\Theta(1)(x)=(\alpha_2(x),0)$. Fixing $P$ as the initial point of the lift, the path $\Theta(t)$ admits a lift $\tilde{\Theta}(t)$ to the Riemannian cone that varies continuously with $x$, and thus the endpoints $\tilde{\Theta}(1)(x)$ for all $x\in[0,1]$ must lie on the same sheet. As a result, the lift $\tilde{\Theta}(t)(x)$ either connects $P$ and $Q_+(x)$ or connects $P$ and $Q_-(x)$ for all $x\in [0,1]$. Since the covering map is a local isometry, the lifted path $\tilde{\Theta}(t)$ has the same length as $\Theta(t)$. By symmetry, it suffices to consider the case that $\tilde{\Theta}(t)(x)$ connects $P$ and $Q_+(x)$ for all $x\in[0,1]$. Applying Minkowski's integral inequality, we have
\begin{align}
    L(\Theta) &= \int_0^1\left(\int_0^1\left(\norm{\frac{d}{dt}\tilde{\Theta}(t)(x)}^c\right)^2 dx\right)^{1/2}dt\\
    &\geq \left(\int_0^1\left(\int_0^1\norm{\frac{d}{dt}\tilde{\Theta}(t)(x)}^cdt\right)^2 dx\right)^{1/2}\\
    &= \left(\int_0^1\left(L^c(\tilde{\Theta}(\cdot)(x))\right)^2 dx\right)^{1/2}\\
    &\geq \left(\int_0^1 d^c(P, Q_+(x))^2 dx\right)^{1/2}\\
    &= \left(\int_0^{1/\sqrt{2}}\left(4-4\cos(\sqrt{2}\pi x)\right)dx + \int_{1/\sqrt{2}}^{1}8dx\right)^{1/2}\\
    &= (8-2\sqrt{2})^{1/2}.
\end{align}
The same estimate holds if $\tilde{\Theta}(t)(x)$ connects $P$ and $Q_{\!-\!}(x)$ for all $x\in [0,1]$.
Taking the infimum of all such paths, we immediately have
\begin{align}
    d^w((\alpha_1,0), (\alpha_2,0))^2 \geq 8-2\sqrt{2}.
\end{align}
On the other hand, for each $x\in[0,1]$, the pointwise distance between $(\alpha_1(x),0)$ and $(\alpha_2(x),0)$ with respect to the fiber metric \eqref{eq:ex.metric.1} is determined by the minimum of the distances between their possible lifts, i.e.,
\begin{align}
    d^w_{x}((\alpha_1(x),0), (\alpha_2(x),0))^2 &= \min\{d^c(P, Q_+(x))^2, d^c(P, Q_-(x))^2\}\\
    &=\begin{cases}
        4-4\cos\left(\sqrt{2}\pi x\right) & 0\leq x\leq 1/2\\
        4-4\cos\left(\sqrt{2}\pi (1-x)\right) & 1/2< x\leq 1.
    \end{cases}
\end{align}
Taking the integral over $M=[0,1]$ of the squared pointwise distance, we have
\begin{align}
    \int_0^1d^w_{x}((\alpha_1(x),0), (\alpha_2(x),0))^2dx % &= \int_0^{1/2}4-4\cos\left(\sqrt{2}\pi x\right) dx + \int_{1/2}^14-4\cos\left(\sqrt{2}\pi (1-x)\right)dx\\
    &= 2\int_0^{1/2}4-4\cos\left(\sqrt{2}\pi x\right) dx\\
    &= 4 - \frac{4\sqrt{2}}{\pi}\sin\left(\frac{\sqrt{2}}{2}\pi\right)
\end{align}
Note that $8-2\sqrt{2}>4>4 - \frac{4\sqrt{2}}{\pi}\sin\left(\frac{\sqrt{2}}{2}\pi\right)$.
It follows immediately that
\begin{align}
    d^w((\alpha_1,0), (\alpha_2,0))^2 > \int_0^1d^w_{x}((\alpha_1(x),0), (\alpha_2(x),0))^2dx.
\end{align}
That is, the distance equality \eqref{eq:distanceequality} does not hold.
\end{example}

This counterexample is due to the nontrivial fundamental group of the space $M_+(2,1)\simeq S^1$ with $\pi_1(S^1) = \ZZ$.  For each $x$, the two possible lifts can lead to paths belonging to different homotopy classes relative to their endpoints, and thus the pointwise minimizing paths cannot be chosen continuously as $x\in [0,1]$ varies. A global path, however, varies smoothly with $x$ and therefore cannot switch between these homotopy classes.

% \begin{align}
%     d^c\left(P(x), Q_+(x)\right)^2 = \begin{cases}
%         4-4\cos\left(\sqrt{2}\pi x\right) & 0\leq x\leq 1/2\\
%         4-4\cos\left(\sqrt{2}\pi (1-x)\right) & 1/2< x\leq 1.
%     \end{cases}
% \end{align}

% In this case, the fiber $(\RR^n\otimes T^*M)_+$ is not simply connected but just path connected. Furthermore, 
% Its fundamental group 
% $\pi_1(M_+(2,1)) = \ZZ$  and $\pi_1(M_+(m+1,m))=\ZZ_2$ for $m>1$.

% The distance equality, in fact, does not hold, as
% two paths that stay in the fiber with the same endpoints may lie in different relative homotopy classes. The homotopy we use in the proof does not exist.

% \newpage

\subsection{The metric completion}

By Corollary \ref{cor:totallygeodesicsubspace.infinite}, the space of weighted full-ranked one forms is geodesically and metrically incomplete. The goal of this section is to characterize its metric completion. For the case $n\geq 2m+1$, the metric completion directly follows from the distance equality \eqref{eq:distanceequality} in the previous section for arbitrary two weighted full-ranked one-forms, as in \cite{cavallucci2022} for the Ebin metric on the space of all Riemannian metrics and in \cite{cavallucci2023metric} for the generalized Ebin metric on the space of full-ranked one-forms. When $m+2\leq n < 2m+1$, since there may not exist a path in the space of weighted full-ranked one-forms connecting two elements, the metric completion needs to be characterized by considering each path component. For $n=m+1$, the fiber has a nontrivial fundamental group and the distance equality \eqref{eq:distanceequality} fails to hold in this case. Characterizing the metric completion may involve considering the universal covers of the fibers. We leave this case for future work.

Recall that the metric completion of the space of weighted full rank matrices $M_+(n,m)\times\RR$ with $n>m$ is given by $\overline{M_+(n,m)\times\RR} = \left(M_+(n,m)\times\RR\right)\cup\{*\}$, with $*$ being an element obtained by identifying all elements $(a, r)\in M(n,m)\times\RR$ with degenerate matrices $\rank(a)<m$, see Theorem~\ref{thm:metriccompletion.wmatrices}.
% For each $x\in M$, the space $M_+(n,m)\times\RR$ can be identified isometrically with the fiber $(\RR^n\otimes T^*_xM)_+\times\RR$ by choosing an orthonormal basis of $T_xM$ with respect to the Riemannian metric $g_0$ on $M$. Define the weighted volume form element on the fiber $\RR^n\otimes T_xM$ as $V_x(\alpha_x, \rho_x) = e^{-\rho_x}\sqrt{\det(g_0(x)^{-1}(\alpha_x^T\alpha_x))}$. We immediately have the following result.
%
% \todo{agin, not accurate}
% \begin{lem}
%     Let $n>m$ and $x\in M$. Then the metric completion of the fiber $(\RR^n\otimes T^*_xM)_+\times\RR$ with respect to the distance $d^w_x$ is given by $\overline{(\RR^n\otimes T^*_xM)_+\times\RR} = ((\RR^n\otimes T^*_xM)_+\times\RR)\cup\{*\}$, where $*$ is a single point that identifies all elements $(\alpha_x, \rho_x)$ with degenerate weighted volume element
%     \begin{align}
%         V_x(\alpha_x, \rho_x) = e^{-\rho_x}\sqrt{\det(g_0(x)^{-1}(\alpha_x^T\alpha_x))} = 0.
%     \end{align}
% \end{lem}
% Now denote by $\overline{(\RR^n\otimes T^*M)_+\times\RR}$ the fiberwise completion with each fiber at $x\in M$ given by the metric completion $\overline{(\RR^n\otimes T^*_xM)_+\times\RR}$. Let $L^2\left(M, \overline{(\RR^n\otimes T^*M)_+\times\RR}\right)$ denote the set of measurable sections $\sigma$ modulo equality $d\mu_{g_0}$-a.e., such that
% $\int_Md^w_x(\sigma(x), *)^2d\mu_{g_0}<\infty$, equipped with distance
% \begin{align}
%     d_{L^2}(\sigma_2, \sigma_2)^2 = \int_M d^w_x(\sigma_1(x), \sigma_2(x))^2d\mu_{g_0}.
% \end{align}
To characterize the metric completion in the infinite case, we denote by $L^2\left(M,\overline{M_+(n,m)\times\mathbb R}\right)$ the space of square integrable maps
$f:M\to\overline{M_+(n,m)\times\mathbb R}$ modulo equality $d\mu_{g_0}$-almost everywhere. Here by square integrable, we mean that
$\int_M d^w_{n\times m}\bigl(f(x),*\bigr)^2\,d\mu_{g_0}(x)<\infty$.
The distance on this $L^2$-space is well-defined and given by
\begin{align}
d_{L^2}(f,g)^2 = \int_Md^w_{n\times m}\bigl(f(x),g(x)\bigr)^2\,d\mu_{g_0}(x).
\end{align}
Since the target space $\overline{M_+(n,m)\times\mathbb R}$ is complete, the $L^2$-space is complete.
We give the following characterization of the metric completion of the space of weighted full-ranked one-forms.

\begin{thm}\label{thm.metriccompletion.strong}
Let $n\geq 2m+1$. Then the metric completion of the space of weighted full-ranked one-forms $\Omega^{1,w}_+(M,\RR^n)$ with respect to the geodesic distance $d^w$ of the weighted generalized Ebin metric \eqref{eq:metric.OneForms.weighted} is isometric to $(L^2(M, \overline{M_+(n,m)\times\RR}), d_{L^2})$.
\end{thm}
\begin{proof}
The proof follows a similar strategy to that of \cite[Theorem 2.6]{cavallucci2023metric}. Here we describe the main steps and also modifications in our setting.

We choose local orthonormal frames with respect to $g_0$ on a finite cover of $M$ and then restrict them to a measurable partitions subordinate to the open cover. Each weighted full-ranked one-form can then be represented as a measurable map from $M$ to $M_+(n,m)\times\RR$. By Theorem 5.4, this defines an isometric embedding from the space of weighted full-ranked one-forms $\Omega^{1,w}_+(M,\RR^n)$ to $L^2(M, \overline{M_+(n,m)\times\RR})$. It remains to show that the image is dense.

Let $f\in L^2(M, \overline{M_+(n,m)\times\RR})$. Note that finite-valued measurable maps are dense in the $L^2$-space of the maps to the completion. %\cite{gigli2021korevaar}
We can choose a finite-valued measurable map $h$ with values weighted full rank matrices $M_+(n,m)\times\RR$ that is arbitrary close to $f$. As in the proof of Theorem \ref{thm:distancequality}, we choose finite pairwise disjoint compact sets $\{F_i\}$ with each $F_i$ contained in a single set of the partition and $h$ constant on $F_i$ such that the complement of their union has arbitrarily small measure. We can then construct a smooth weighted one-form $(\alpha, \rho)$ using cutoff functions so that its image agrees with $h$ on each $F_i$. However, $\alpha$ may fail to be full-ranked for $x$ not in $F_i$. Now as in the proof of Lemma \ref{lem:existense.smoothpath}, the transversality argument allows us to perturb $(\alpha, \rho)$ slightly to a smooth weighted full-ranked one form $(\tilde\alpha, \tilde\rho)$ such that its image are uniformly close to $h$ on the union of $\{F_i\}$. In addition, the pointwise distance between the image of $(\tilde\alpha, \tilde\rho)$ and $h$ are bounded above by the distance formula \eqref{eq:distance2*}, since their weighted volume elements are bounded above on $M$. The result then follows as the measure of the remaining set can be arbitrarily small.  
\end{proof}

\begin{thm}\label{thm.metriccompletion.weak}
    Let $m+2\leq n< 2m+1$. Then each path component of the space of weighted full-ranked one-forms embeds isometrically into the $L^2$-space, and its metric completion is given by its $L^2$-closure.
    %in $(L^2(M, \overline{M_+(n,m)\times\RR}), d_{L^2})$.
\end{thm}
\begin{proof}
    By considering the distance equality \eqref{eq:distanceequality} on each path component, the proof follows the same argument as in Theorem \ref{thm.metriccompletion.strong}.
\end{proof}

The space of weighted full-ranked one-forms $\Omega^{1,w}_+(M,\RR^n)$ in the case $m+2\leq n< 2m+1$ may have several path components, while the space $L^2(M, \overline{M_+(n,m)\times\RR})$ is always path connected when $n>m$.
By Theorem \ref{thm.metriccompletion.weak}, each path component embeds isometrically into this common $L^2$-space, and these embeddings send the added point $*$ of each component to the same constant map $0$. In particular, for arbitrary weighted full-ranked one-form $(\alpha,\rho)\in\Omega^{1,w}_+(M,\RR^n)$, we have
\begin{align}\label{eq:distance2*.infinite}
d^w((\alpha,\rho),0)^2 = \frac{4\lambda}{1+m\lambda} \int_Me^{-\rho}\sqrt{\det\left(g_0^{-1}\alpha^T\alpha\right)}d\mu_{g_0},
\end{align}
which follows directly from the pointwise version \eqref{eq:distance2*} and holds for all $n> m$. Here we continue to use $d^w$ to denote the geodesic distance on the metric completion of each path component. The $L^2$-space therefore provides an ambient space in which the images of elements from different components can be connected in the $L^2$-space by joining their radial path through the constant map $0$. However, there is no isometric embedding of the entire space $\Omega^{1,w}_+(M,\RR^n)$ into the $L^2$-space. The geodesic distance is preserved only for elements in the same component.

Next, we give an alternative formulation for the metric completion of the space of weighted full-ranked one-forms just as in \cite{cavallucci2023metric} for the unweighted case. We call that a section $(\alpha, \rho): M\to(\RR^n\otimes T^*M)\times\RR$ has finite weighted volume if both $\alpha$ and $\rho$ are measurable and satisfy
\begin{align}
    \int_Me^{-\rho(x)}\sqrt{\det\left(g_0(x)^{-1}(\alpha^T\alpha)(x)\right)}d\mu_{g_0}<\infty.
\end{align}
We denote by $\hat\Omega^{1,w}_+(M,\RR^n)$ the space of finite weighted-volume sections of the fiber bundle $(\RR^n\otimes T^*M)\times\RR$ modulo the equavalence relation $(\alpha, \rho)\sim(\beta, \tau)$ if and only if
\begin{align}
    (\alpha, \rho)(x)\neq(\beta, \tau)(x) \Longrightarrow \rank(\alpha(x))<m \text{ and } \rank(\beta(x))<m
\end{align}
holds $\mu_{g_0}$-almost everywhere.

\begin{thm}
    Let $n>m$. Then there is a bijection between the space $\hat\Omega^{1,w}_+(M,\RR^n)$ and the space $L^2(M, \overline{M_+(n,m)\times\RR})$.
\end{thm}
\begin{proof}
The proof is analogous to that of \cite[Proposition 2.7]{cavallucci2023metric}, with the scalar component included and the finite volume condition replaced by the finite weighted-volume condition. Note that the latter condition is equivalent to the square integrable condition following directly from the distance formula \eqref{eq:distance2*}.
\end{proof}

\section*{AI Declaration}
During preparation of this work, the author used ChatGPT to assist with developing the proofs for Theorem \ref{thm:metriccompletion.wmatrices} and for the results in Section \ref{sec:metricgeometry.weightedOneforms}. The author takes full responsibility for the paper.

% \newpage
% \begin{itemize}
% \item Introduction
% \item The weighted generalized Ebin metric
% \begin{itemize}
%     \item the generalized Ebin metric
%     \item the weighted generalized Ebin metric
%     \item maybe the invariance and the product structure?
% \end{itemize}

% \item Metric geometry of the weighted matrices
% \begin{itemize}
%     \item geodesic formula
%     \item metric completion
% \end{itemize}

% \item Metric geometry of the infinite case
% \begin{itemize}
%     \item geodesic distance equality
%     \item metric completion
%     \item Maybe low-dimensional case with explicit formulas for BVP?
% \end{itemize}

% \item applications, curves (explicit formulas of geodesics BVP)
% \end{itemize}


\bibliographystyle{sn-basic}
\bibliography{refs}% common bib file

@book{bridson2013metric,
  title={Metric spaces of non-positive curvature},
  author={Bridson, Martin R and Haefliger, Andr{\'e}},
  year={2013},
  publisher={Springer Science \& Business Media}
}

@article{cavallucci2023metric,
  title={The metric completion of the space of vector-valued one-forms},
  author={Cavallucci, Nicola and Su, Zhe},
  journal={Annals of Global Analysis and Geometry},
  volume={64},
  number={2},
  pages={10},
  year={2023},
  publisher={Springer}
}

@article{cavallucci2022,
  title={The ${L}^{2}$-completion of the space of {R}iemannian metrics is {CAT}$(0)$: {A} shorter proof},
  author={Cavallucci, Nicola},
  journal={Proceedings of the American Mathematical Society},
  volume={151},
  number={07},
  pages={3183--3187},
  year={2023}
}

@article{hartman2023elastic,
  title={Elastic shape analysis of surfaces with second-order sobolev metrics: a comprehensive numerical framework},
  author={Hartman, Emmanuel and Sukurdeep, Yashil and Klassen, Eric and Charon, Nicolas and Bauer, Martin},
  journal={International Journal of Computer Vision},
  volume={131},
  number={5},
  pages={1183--1209},
  year={2023},
  publisher={Springer}
}

@article{su2020shape,
	title={Shape analysis of surfaces using general elastic metrics},
	author={Su, Zhe and Bauer, Martin and Preston, Stephen C and Laga, Hamid and Klassen, Eric},
	journal={Journal of Mathematical Imaging and Vision},
	volume={62},
	number={8},
	pages={1087--1106},
	year={2020},
	publisher={Springer}
}

@incollection{lee2003introduction,
	title={Introduction to Smooth Manifolds},
	author={Lee, J.M.},
	series={Graduate Texts in Mathematics},
	year={2003},
	publisher={Springer}
}

@article{jermyn2012SRNF,
	title={Elastic Shape Matching of Parameterized Surfaces Using Square Root Normal Fields},
	author={Ian H. Jermyn and Sebastian Kurtek and Eric Klassen and Anuj Srivastava},
	journal={Computer Vision – ECCV 2012},
	pages={804--817},
	year={2012},
}

@article{bauer2021oneforms,
	title={A diffeomorphism-invariant metric on the space of vector-valued one-forms},
	author={Bauer, Martin and Klassen, Eric and Preston, Stephen C and Su, Zhe},
	journal={Pure and Applied Mathematics Quarterly},
	volume={17},
	number={1},
	pages={141-–183},
	year={2021}
}

@article{khesin2013geometry,
  title={Geometry of diffeomorphism groups, complete integrability and geometric statistics},
  author={Khesin, B and Lenells, Jonatan and Misio{\l}ek, G and Preston, Stephen C},
  journal={Geometric and Functional Analysis},
  volume={23},
  number={1},
  pages={334--366},
  year={2013},
  publisher={Springer}
}

@article{michor2005vanishing,
  title={Vanishing geodesic distance on spaces of submanifolds and diffeomorphisms},
  author={Michor, Peter W and Mumford, David},
  journal={Doc. Math},
  volume={10},
  pages={217--245},
  year={2005}
}

@article{bauer2018vanishing,
  title={Vanishing distance phenomena and the geometric approach to {SQG}},
  author={Bauer, Martin and Harms, Philipp and Preston, Stephen C},
  journal={Archive for Rational Mechanics and Analysis},
  volume={235},
  number={3},
  pages={1445--1466},
  year={2020},
  publisher={Springer}
}

@article{bauer2013geodesic,
  title={Geodesic distance for right invariant {S}obolev metrics of fractional order on the diffeomorphism group},
  author={Bauer, Martin and Bruveris, Martins and Harms, Philipp and Michor, Peter W},
  journal={Annals of Global Analysis and Geometry},
  volume={44},
  number={1},
  pages={5--21},
  year={2013},
  publisher={Springer}
}

@article {eliashberg1993biinvariant,
    AUTHOR = {Eliashberg, Yakov and Polterovich, Leonid},
     TITLE = {Bi-invariant metrics on the group of {H}amiltonian
              diffeomorphisms},
   JOURNAL = {Internat. J. Math.},
  FJOURNAL = {International Journal of Mathematics},
    VOLUME = {4},
      YEAR = {1993},
    NUMBER = {5},
     PAGES = {727--738},
      ISSN = {0129-167X},
   MRCLASS = {58D05 (58B25 58F05)}
}

@article{friedrich1991fisher,
  title={Die {F}isher-Information und symplektische Strukturen},
  author={Friedrich, Thomas},
  journal={Mathematische Nachrichten},
  volume={153},
  number={1},
  pages={273--296},
  year={1991},
  publisher={Wiley Online Library}
}

@article{DeWitt67,
	Author = {DeWitt, B. S.},
	Journal = {Phys. Rev.},
	Pages = {1113--1148},
	Title = {Quantum {t}heory {o}f {g}ravity. {I}. {T}he {c}anonical {t}heory},
	Volume = {160 (5)},
	Year = {1967}}

@article{gil1991riemannian,
  title={THE {R}IEMANNIAN MANIFOLD OF ALL {R}IEMANNIAN METRICS},
  author={Gil-Medrano, Olga and Michor, Peter W},
  journal={Quarterly Journal of Mathematics (Oxford)},
  volume={42},
  pages={183--202},
  year={1991}
}

@inproceedings{ebin1970manifold,
  title={The manifold of {R}iemannian metrics, In: Global Analysis, Berkeley, Calif., 1968},
  author={Ebin, David G},
  booktitle={Proc. Sympos. Pure Math.},
  volume={15},
  pages={11--40},
  year={1970}
}

@article{freed1989basic,
  title={The basic geometry of the manifold of {R}iemannian metrics and of its quotient by the diffeomorphism group.},
  author={Freed, Daniel S and Groisser, David and others},
  journal={The Michigan Mathematical Journal},
  volume={36},
  number={3},
  pages={323--344},
  year={1989},
  publisher={The University of Michigan}
}

@article{clarke2010metric,
  title={The metric geometry of the manifold of {R}iemannian metrics over a closed manifold},
  author={Clarke, Brian},
  journal={Calculus of Variations and Partial Differential Equations},
  volume={39},
  number={3-4},
  pages={533--545},
  year={2010},
  publisher={Springer}
}

@article{clarke2013completion,
  title={The completion of the manifold of {R}iemannian metrics},
  author={Clarke, Brian},
  journal={Journal of Differential Geometry},
  volume={93},
  number={2},
  pages={203--268},
  year={2013},
  publisher={Lehigh University}
}

@article{clarke2013geodesics,
  title={Geodesics, distance, and the {CAT}(0) property for the manifold of {R}iemannian metrics},
  author={Clarke, Brian},
  journal={Mathematische Zeitschrift},
  volume={273},
  number={1-2},
  pages={55--93},
  year={2013},
  publisher={Springer}
}

@article{clarke2011riemannian,
  title={The {R}iemannian ${L}^2$ topology on the manifold of {R}iemannian metrics},
  author={Clarke, Brian},
  journal={Annals of Global Analysis and Geometry},
  volume={39},
  number={2},
  pages={131--163},
  year={2011},
  publisher={Springer}
}

\end{document}